\documentclass[cjm]{ipart}
\usepackage{physics} 
\RequirePackage{hyperref}

\DeclareMathOperator{\ran}{ran}

\startlocaldefs
\theoremstyle{plain}
\newtheorem{thm}{Theorem}[section]
\newtheorem{definition}{Definition}[section]
\newtheorem{remark}{Remark}[section]
\newtheorem{example}{Example}[section]
\newtheorem{lemma}{Lemma}[section]

\newtheorem{prop}{Proposition}[section]

\endlocaldefs

\pubyear{2026}
\volume{0}
\issue{0}
\firstpage{1}
\lastpage{1}

\begin{document}
\begin{frontmatter}
		\title[Williamson Normal Form]{Williamson Normal Form for Symmetric Operators on Infinite‑dimensional Spaces
		}
		
		\begin{aug}
			\author{\fnms{Anmary} \snm{Tonny}\thanksref{t2}\ead[label=e1]{anmarytonny97@gmail.com}},
			\address{Statistics and Mathematics Unit, Indian Statistical Institute, Bangalore Centre, 8th
Mile Mysore Road, Bangalore 560059, India\\
				\printead{e1}}
			\author{\fnms{V. B. Kiran} \snm{Kumar}\thanksref{t3}\ead[label=e2]{vbk@cusat.ac.in}},
			\address{Department of Mathematics, Cochin University of Science and Technology, India 682022\\
				\printead{e2}}
			\and
			\author{\fnms{Tiju Cherian} \snm{John} \thanksref{t4}
				\ead[label=e3]
				{tijuj@goa.bits-pilani.ac.in}%
			}
			\address{Department of Mathematics, BITS-Pilani, K K Birla Goa Campus, India \\
				\printead{e3}\\
			}
			
			\thankstext{t2}{Anmary Tonny thanks the Department of Science and Technology, Government of India, for support through the INSPIRE Ph.D.\ fellowship (Fellowship No. IF190858).}
			\thankstext{t3}{V. B. Kiran Kumar acknowledges the financial support of ANRF via the SERB SURE Project (File No.\ SUR/2022/003340).}
			\thankstext{t4}{Tiju Cherian John acknowledges the New Faculty Seed Grant VII from BITS Pilani (Grant Reference: N7/26/751 ) and the PMECRG grant  from ANRF (File No.\ ANRF/ECRG/2025/003716). }
			
		\end{aug}
		\received{\sday{0} \smonth{0} \syear{0000}}
		\begin{abstract}
Williamson normal form (WNF) diagonalises a positive-definite real matrix of even order via a symplectic congruence; Mishra [\emph{J. Symplectic Geom.}, accepted in 2026] characterised the real symmetric matrices admitting such a form.  We study the corresponding problem for bounded symmetric operators on an infinite-dimensional symplectic Hilbert space of the form $\mathcal{H}\oplus\mathcal{H}$ with a symplectic form given by $J=\big[\begin{smallmatrix}
  0&I\\-I&0
\end{smallmatrix}\big]$. 
We show that Mishra's geometric conditions remain necessary but not sufficient, in general. They are, however, sufficient for closed-range operators. In particular,
a positive semidefinite operator with closed range admits a
WNF if and only if its kernel is strongly
symplectic, that is, the compression of the symplectic structure
operator $J$ to the kernel is boundedly invertible. This highlights
the distinction between weak and strong symplectic subspaces, which does
not arise in finite dimensions. We provide examples illustrating
this distinction and demonstrating the failure of the geometric
characterisation in the absence of the closed-range assumption. For an arbitrary bounded symmetric operator $A$, we show that WNF exists if and only if its Hamiltonian group
$\{e^{tJA}:t\in\mathbb R\}$ is uniformly bounded. We give a direct proof
of this consequence of the classical unitarisation results of Cook, and
Segal. We also prove that whenever a
WNF of the form $M^TAM=D\oplus D$ exists, the symmetric
operator $D$ is unique up to orthogonal conjugation. 
\end{abstract}
		
		\begin{keyword}[class=AMS]
			\kwd[Primary ]{	47B15} 	
			\kwd[; secondary ]{46C05}
		\end{keyword}

		\begin{keyword}
			\kwd{Williamson Normal Form; Symplectic Maps; Symplectic Spaces}
			
		\end{keyword}
		
	\end{frontmatter}

	\section{Introduction}

Symplectic structures on real Hilbert spaces appear naturally in Hamiltonian partial
	differential equations, quantum field theory, and infinite‑dimensional dynamical
	systems~\cite{bchall,hofer, Nam2016-ps}.  A non‑degenerate,
	skew‑symmetric bilinear form on a real Hilbert space $\mathcal{H}$ is called a symplectic form and an invertible bounded linear operator 
	 is called \emph{symplectic} if it preserves this form. In the case of finite‑dimensions,
	symplectic matrices and their invariants are central objects in linear symplectic
	geometry, and their structure theory is classical~\cite{mag02,mag01}. A landmark
	result is Williamson normal form~\cite{jw01}, which gives a complete symplectic
	classification of positive definite real matrices of even order and plays a
	fundamental role in stability theory and quantization~\cite{arnold}. Throughout the article, a positive operator or a positive matrix is understood to be positive semidefinite; in particular, it need not be invertible. The Williamson normal form for positive definite real matrices is given below.
	
	\begin{thm}[Williamson’s normal form~\cite{jw01}]\label{wnffd}
		Let $A$ be a positive‑definite real matrix of order $2n$. Then there exist a
		symplectic matrix $M$ of order $2n$ and a positive‑definite diagonal matrix $D$
		of order $n$ such that
		\[
		M^{T}AM = \begin{bmatrix} D & 0 \\ 0 & D \end{bmatrix}.
		\]
		The diagonal entries of $D$ are unique up to permutation; they are called the
		\emph{symplectic eigenvalues} of $A$, denoted by $\sigma_{\mathrm{sy}}(A)$.
	\end{thm}
	
	Recall that a real matrix $M$ of order $2n$ is symplectic if $M^{T}JM=J$,
	where $J = \begin{bmatrix} 0 & I_n \\ -I_n & 0 \end{bmatrix}$ and $I_n$ is the identity matrix of order $n$.
	
	The finite‑dimensional theory has been extensively developed; we mention the contributions of Maurice de Gosson~\cite{mag02,mag01}, K. R. Parthasarathy~\cite{Parbook,Par10,Par13,Par15},
	Rajendra Bhatia and Tanvi Jain~\cite{rbt01,bhatia_jain_2021}, Arvind et al.~\cite{arvindpramana},
	Tanvi Jain and H. K. Mishra~\cite{jain2022derivatives}, N. T. Son and T. Stykel~\cite{tracemin},
	Tin Y. Tam~\cite{tyt01}, Brian C. Hall~\cite{bchall}, G. Adesso et al.~\cite{AdRaSa14},
	Y. Lim and F. Hiai~\cite{logmaj}, M. Idel et al.~\cite{wolf}, C. Weedbrook et al.~\cite{weedbrooketal2012}
	and R. Devendra et al.~\cite{repsumtiju}, among others. These works treat symplectic
	groups, quantum Gaussian states and channels, log‑majorization, perturbation bounds,
	Lidskii‑type theorems, interlacing relations, and trace minimization for symplectic
	eigenvalues. More recently Kamat and Tonny in \cite{kamattonny2026simultaneous} have proved a simultaneous Williamson normal form for symplectically commuting positive operators using a direct integral version of Williamson normal form for positive operators on real separable Hilbert spaces. Our starting point is the recent characterization by Mishra~\cite{hkm01}
	of those real symmetric matrices (of even order) that admit a Williamson normal form.
	
	The infinite‑dimensional analogue for positive invertible operators on a real
	separable Hilbert space was obtained by Bhat and John~\cite{bv01} and is as follows.
	
	\begin{thm}[Williamson’s normal form for positive invertible operators~\cite{bv01}]\label{wnfifd}
		Let $\mathcal{H}$ be a real separable Hilbert space and let $A$ be a positive
		invertible operator on $\mathcal{H}\oplus\mathcal{H}$. Then there exists a positive invertible operator $D$ on $\mathcal{H}$ and a bounded invertible symplectic operator $M$ on 	$\mathcal{H}\oplus\mathcal{H}$ such that
		\[
		M^{T}AM = \begin{bmatrix} D & 0 \\ 0 & D \end{bmatrix}.
		\]
		The operator $D$ is unique up to conjugation by an orthogonal transformation.
	\end{thm}
	
	Here a bounded, invertible linear operator $M$ on $\mathcal{H}\oplus\mathcal{H}$ is called
	\emph{symplectic} if $M^{T}JM = J$, where $J = \begin{bmatrix} 0 & I \\ -I & 0 \end{bmatrix}$
	and $I$ is the identity on $\mathcal{H}$. The spectrum of $D$ is the \emph{symplectic
		spectrum} of $A$, denoted $\sigma_{\mathrm{sy}}(A)$. This infinite‑dimensional theory
	was originally motivated by the study of Gaussian states in infinite‑mode systems, and
	symplectic methods are indispensable tools in that context~\cite{john2018infinite, bv02, Nam2016-ps, Yeh1992-tp}.

    The present article addresses a natural extension of Williamson normal form to bounded symmetric operators (not necessarily strictly positive) on $\mathcal{H}\oplus\mathcal{H}$. The finite‑dimensional case for positive semidefinite matrices appeared as a remark in Jain and Mishra \cite{jain2022derivatives}, and a proof can be seen in Son and Stykel~\cite[Theorem 2.2]{tracemin}. Mishra~\cite[Theorem 3.1]{hkm01} proved the general symmetric case. We thus have the following two theorems in the finite-dimensional setting.
	
	\begin{thm}[Williamson’s normal form for positive semidefinite matrices~\cite{jain2022derivatives, tracemin}]\label{thmwnfpositivematrix}
		Let $A$ be a positive real matrix of order $2n$.  Then there exists a symplectic
		matrix $M$ and a positive diagonal matrix $D$ such that
		\begin{equation}\label{eqwnfpositivematrix}
			M^{T}AM = \begin{bmatrix} D & 0 \\ 0 & D \end{bmatrix}
		\end{equation}
		if and only if $\ker(A)$ is a symplectic subspace of $\mathbb{R}^{2n}$.  The diagonal
		entries of $D$ are unique up to permutation.
	\end{thm}
	
	\begin{thm}[Williamson’s normal form for symmetric matrices~\cite{hkm01}]\label{thmwnfsymmetricmatrix}
		Let $A$ be a real symmetric matrix of order $2n$.  Then there exists a symplectic
		matrix $M$ and a diagonal matrix $D$ such that
		\begin{equation}\label{eqwnfsymmetricsysubsps}
			M^{T}AM = \begin{bmatrix} D & 0 \\ 0 & D \end{bmatrix}
		\end{equation}
		if and only if there exist symplectic subspaces $\mathcal{W}_-,\mathcal{W}_0,\mathcal{W}_+$
		of $\mathbb{R}^{2n}$ with the following properties:
		\begin{enumerate}
			\item $\mathcal{W}_-,\mathcal{W}_0,\mathcal{W}_+$ are pairwise symplectically
			orthogonal symplectic subspaces and
			$\mathcal{W}_-+\mathcal{W}_0+\mathcal{W}_+=\mathbb{R}^{2n}$;
			\item each $\mathcal{W}_*$ is invariant under $JA$;
			\item $A$ is negative definite on $\mathcal{W}_-$, $\ker(A)=\mathcal{W}_0$, and
			$A$ is positive definite on $\mathcal{W}_+$.
		\end{enumerate}
	\end{thm}
	
	Extending these finite‑dimensional results to the infinite‑dimensional setting is non‑trivial.  Finite dimensions allow one to decompose a symplectic space into a symplectic subspace and its symplectic orthogonal complement; this need not hold in infinite dimensions without additional assumptions.  Moreover, many arguments that rely on the existence of a symplectic basis or on compactness of the unit ball do not carry over.

The article is organised as follows. In Section \ref{sec:main-results}, we state the mains results and discuss the geometric ideas underpinning proofs of our results. In Section~\ref{secpreliminaries}, we discuss the
necessary definitions and elementary facts about symplectic Hilbert spaces, and we state
Williamson normal form for positive invertible operators on a general real separable
symplectic Hilbert space (Theorem~\ref{lem:WNF}), which is a minor generalisation of the main result in \cite{bv01}; the proof is deferred to
Appendix~\ref{secappendix}. In Section~\ref{secwnfsymmetric}, we prove the main
result of the article, Williamson normal form for symmetric operators
(Theorem~\ref{thmwnfgeneralsysubsps}), together with the uniqueness of the normal form
(Proposition~\ref{wnfuniqprop}). In Section~\ref{secwnfpositive}, we specialize these
results to positive operators (Theorem~\ref{thmWNFforpositiveoperators}) and present
examples that illustrate the role of the hypotheses appearing in the normal form. In Section \ref{sec:dynamical-wnf}, we prove the dynamical characterization via uniform boundedness of the Hamiltonian group. We establish a complete characterization without any closed-range assumption, that is, we prove that an arbitrary bounded symmetric operator $A$ admits a Williamson normal form if and only if its associated Hamiltonian group $\{e^{tJA} : t \in \mathbb{R}\}$ is uniformly bounded (Theorem \ref{thm:dynamical-wnf}) and clarify its connection to the unitarization results of Cook \cite{cook1966hilbertian} and Segal \cite{segal1966conjugacy}, and give an alternative proof of Theorem \ref{thmwnfgeneralsysubsps}. We
conclude the article in Section~\ref{secconclusion} with a discussion of the results obtained and a list of open problems.

\section{Statement and Geometric Ideas in the Main Result}\label{sec:main-results}

We now state our main result, Williamson normal form for symmetric operators, and discuss the main ideas in the proof. The theorem identifies necessary conditions for the existence of Williamson normal form, similar to those obtained in the finite-dimensional case, Theorem \ref{thmwnfsymmetricmatrix}. In the converse direction, we prove that these conditions are sufficient when the range of the operator is closed.

\begin{thm} \label{thmwnfgeneralsysubsps}
 Let \(A\) be a bounded symmetric operator on a real symplectic Hilbert space
		\((\mathcal{H}\oplus\mathcal{H}, \langle \cdot, J \cdot \rangle ) \), where $J=\begin{bmatrix}
    0&I\\-I&0
\end{bmatrix}$. 
		\begin{enumerate}
			\item[(i)] If there exists a symplectic operator \(M\) on
			\(\mathcal{H}\oplus\mathcal{H}\) and a symmetric operator \(D\) on \(\mathcal{H}\)
			such that
			\begin{equation}\label{eqwnfgeneralsysubsps}
				M^{T}AM = \begin{bmatrix} D & 0 \\ 0 & D \end{bmatrix},
			\end{equation}
			then there exist symplectic subspaces \(\mathcal{W}_-,\mathcal{W}_0,\mathcal{W}_+\)
			of \(\mathcal{H}\oplus\mathcal{H}\) with the following properties:
	\begin{enumerate}
	\item \(\mathcal{W}_-,\mathcal{W}_0,\mathcal{W}_+\) are pairwise symplectically
	orthogonal symplectic subspaces and $
\mathcal H\oplus\mathcal H
=\mathcal W_-+\mathcal W_0+\mathcal W_+$
	; 
        
\item each \(\mathcal{W}_*\) is invariant under \(JA\), where $*\in \{0,+,-\}.$
\item \(A\) is negative definite on \(\mathcal{W}_-\),
	\(\ker A=\mathcal{W}_0\), and \(A\) is positive definite on \(\mathcal{W}_+\).
\end{enumerate}

\item[(ii)] Conversely, assume that the range \(\operatorname{ran}A\) is closed and that there exist symplectic
subspaces
\(\mathcal{W}_-,\mathcal{W}_0,\) and \(\mathcal{W}_+\) satisfying the three conditions above. Then there exist a
symplectic operator \(M\) on \(\mathcal{H}\oplus\mathcal{H}\) and a symmetric
operator \(D\) on \(\mathcal{H}\) such that
\eqref{eqwnfgeneralsysubsps} holds.
\item[(iii)] Whenever \eqref{eqwnfgeneralsysubsps} holds, the operator \(D\) is unique up to conjugation by an orthogonal transformation.
		\end{enumerate}
	\end{thm}
\begin{remark}
    Note that our theorem states that the conditions (a), (b) and (c) in statement (i) are necessary and sufficient for the Williamson normal form of closed-range operators.
\end{remark}
Let us  now discuss the  geometric ideas behind the proof of the main theorem. For a bounded symmetric operator \(D\) on \(\mathcal H\), let
\[
\mathcal H=\mathcal H_-\oplus\mathcal H_0\oplus\mathcal H_+
\]
be the orthogonal decomposition determined by its negative, zero, and positive spectral subspaces. 
Doubling these gives
\[
\mathcal E_*
   :=\mathcal H_*\oplus\mathcal H_*,
   \qquad *= -,0,+,
\]
and therefore
\[
\mathcal H\oplus\mathcal H
=
\mathcal E_-\oplus_s\mathcal E_0\oplus_s\mathcal E_+.
\]
Each \(\mathcal E_*\) is automatically a symplectic subspace because of Lemma \ref{lemmaEplusEprop} and Example \ref{item: j-invariant-symplectic}.

Suppose now that a bounded symmetric operator \(A\) admits a Williamson normal form
\[
M^TAM=D\oplus D.
\]
The symplectic transformation \(M\) then transports \(\mathcal E_*\)  to
\[
\boxed{\mathcal W_*=M\mathcal E_*}.
\]
So the geometric content of part (i) Theorem \ref{thmwnfgeneralsysubsps} is the picture
\[
\boxed{
\begin{array}{ccccc}
\mathcal E_- & \oplus_s & \mathcal E_0 & \oplus_s & \mathcal E_+\\[2mm]
\downarrow M &&\downarrow M&&\downarrow M\\[2mm]
\mathcal W_- & \oplus_s & \mathcal W_0 & \oplus_s & \mathcal W_+
\end{array}}
\]
with
\[
\begin{array}{c|c|c}
\mathcal W_-&\mathcal W_0&\mathcal W_+\\ \hline
A<0&A=0&A>0.
\end{array}
\]

For the converse part, (ii), of the theorem, the symplectically orthogonal
decomposition gives a bounded isomorphism from the Hilbert direct sum of the
three sectors to \(\mathcal H\oplus\mathcal H\). Under this isomorphism the
ambient symplectic form becomes the direct sum of its restrictions to the
sectors. Since the ambient operator \(J\) is boundedly invertible, the compression of \(J\) to each sector is boundedly invertible on that sector. Thus each sector is a strongly symplectic subspace (Definition~\ref{def:strongly-symplectic}). Consequently, each sector can be identified symplectically with a standard doubled space of the form
\[
\mathcal W_*\simeq K_*\oplus K_*.
\]
The \(JA\)-invariance makes the three sectors mutually orthogonal for the
bilinear form of \(A\). One can then apply the Williamson normal form to the negative of the form on the negative sector and to the form on
the positive sector, and finally assemble the normal forms. Schematically,

\[
\boxed{
\begin{array}{c@{\qquad}c@{\qquad}c@{\qquad}c@{\qquad}c}
\mathcal W_-
&
\oplus_s
&
\mathcal W_0
&
\oplus_s
&
\mathcal W_+
\\[1mm]
A<0
&
&
A=0
&
&
A>0
\\[1mm]
\downarrow
&
&
\downarrow
&
&
\downarrow
\\[1mm]
(-G_-)\oplus(-G_-)
&
&
0\oplus 0
&
&
G_+\oplus G_+
\\[1mm]
\multicolumn{5}{c}{
\downarrow\ \text{rearrange the coordinates}
}
\\[1mm]
\multicolumn{5}{c}{
D\oplus D,
\qquad
D=(-G_-)\oplus 0\oplus G_+
}
\end{array}}
\]

This also clarifies the role of the closed-range assumption. After the kernel
has been separated, closedness of \(\operatorname{ran}A\) ensures that the
operators representing the strictly positive and strictly negative forms on
their respective sectors have closed range and hence are boundedly invertible.
This allows the positive invertible Williamson theorem to be applied to these pieces.

The final assertion of the theorem shows that although the symplectic transformation \(M\) is far from unique, the operator \(D\) is determined uniquely up to orthogonal conjugation.

\section{Preliminaries} \label{secpreliminaries}
Throughout this article, all Hilbert spaces are assumed to be real and separable, unless stated otherwise.

\subsection{Symplectic Hilbert spaces}
Let $\mathcal{H}$ be a real separable Hilbert space with inner product $\langle\cdot,\cdot\rangle$. A
bounded bilinear form $\omega$ on $\mathcal{H}$ is called \emph{anti-symmetric} if
$\omega(x,y)=-\omega(y,x)$, for all $x,y\in\mathcal{H}$, and \emph{non-degenerate} if for
every $x\neq 0$, there exists $y$ such that $\omega(x,y)\neq 0$.

Let $\omega$ be a bounded bilinear form on
$\mathcal{H}$. For each fixed $y\in\mathcal{H}$, the map $x\mapsto\omega(x,y)$ is a bounded
linear functional, so by the Riesz representation theorem there is a unique vector
$Jy\in\mathcal{H}$ such that
\[
\omega(x,y)=\langle x,Jy\rangle,\qquad\text{for all }x\in\mathcal{H}.
\]
By uniqueness, $y\mapsto Jy$ is linear and $\|Jy\|=\underset{\|x\| = 1}{\sup} |\omega(x,y)|$, so $J$ is a
bounded operator on $\mathcal{H}$ with $\|J\|=\|\omega\|$. Moreover,
\begin{itemize}
  \item $\omega$ is anti-symmetric if and only if $J^{T}=-J$. Indeed,
  $\omega(y,x)=\langle y,Jx\rangle=\langle J^{T}y,x\rangle$, so
  $\omega(x,y)=-\omega(y,x)$, for all $x,y$ is equivalent to $\langle x,Jy\rangle=-\langle x,J^{T}y\rangle$, for all $x,y$, that is, $J=-J^{T}$.
  \item If $\omega$ is anti-symmetric, then $\omega$ is non-degenerate if and only if $J$ is
  injective. Indeed, $\omega(x,y)=0$, for all $y$ means $\langle x, Jy \rangle = \langle J^{T}x,y\rangle=0$, for all $y$, that is, $J^{T}x=-Jx=0$. 
\end{itemize}

Conversely, let $J$ be a bounded, injective,
skew-symmetric operator on $\mathcal{H}$ (that is, $J^{T}=-J$). Then
\[
\omega(x,y):=\langle x,Jy\rangle; \,\, x,y\in \mathcal{H},
\]
is a bounded, anti-symmetric, non-degenerate bilinear form, and $J$ is exactly the operator
that the Riesz representation theorem associates to $\omega$ above. From $J^{T}=-J$ we also
obtain $\omega(x,x)=\langle x,Jx\rangle=0$, for all $x$.

\medskip
\noindent Thus bounded anti-symmetric non-degenerate forms on $\mathcal{H}$ correspond
bijectively to bounded, injective, skew-symmetric operators $J$ on $\mathcal{H}$. The pair
$(\mathcal{H},\omega)$ is called a \emph{symplectic Hilbert space}, and we write
$(\mathcal{H},\langle\cdot,J\cdot\rangle)$ when the operator $J$ needs to be indicated.

\begin{definition}\label{def:strongly-symplectic}
A closed linear subspace $\mathcal{W}\subseteq\mathcal{H}$ is called a \emph{symplectic
subspace} if the restriction of $\omega(\cdot, \cdot) = \langle\cdot,J\cdot\rangle$ to $\mathcal{W}$ is
non-degenerate, that is, for every non-zero $x\in\mathcal{W}$, there exists $y\in\mathcal{W}$
such that $\langle x,Jy\rangle\neq 0$.

Let $P_{\mathcal W}$ be the orthogonal projection onto $\mathcal W$. The
restricted form is represented by the operator
\[
J_{\mathcal W}:=P_{\mathcal W}J|_{\mathcal W}:\mathcal W\to\mathcal W,
\qquad
\omega(x,y)=\langle x,J_{\mathcal W}y\rangle,
\quad\text{for all }x,y\in\mathcal W.
\]
Thus $\mathcal W$ is symplectic if and only if $J_{\mathcal W}$ is injective.
We call $\mathcal W$ a \textbf{strongly symplectic subspace} if
$J_{\mathcal W}$ is boundedly invertible on $\mathcal W$.
\end{definition}

\begin{example} \label{item: j-invariant-symplectic} Every closed $J$-invariant subspace $\mathcal{W}\subseteq\mathcal{H}$ is a symplectic
subspace. Indeed, let $x\in\mathcal{W}$ be non-zero. Since $\mathcal{W}$ is $J$-invariant,
$y:=-Jx\in\mathcal{W}$ and
\[
\langle x,Jy\rangle=\langle x,-J^{2}x\rangle=\langle x,J^{T}Jx\rangle=\|Jx\|^{2}>0,
\]
because $J$ is injective. Hence the restriction of $\langle\cdot,J\cdot\rangle$ to
$\mathcal{W}$ is non-degenerate.
  \end{example}

\begin{definition}
    For a subset $E\subseteq\mathcal{H}$, its \emph{symplectic orthogonal complement} is
\[
E^{\perp_s}:=\{x\in\mathcal{H} : \langle x,Jy\rangle=0,\ \text{for all }y\in E\}.
\]
\end{definition}

\begin{remark} \label{rem:perpsproperties}
    \begin{enumerate}
        \item For $E \subseteq \mathcal{H}$, $E^{\perp_s}$ is always a closed subspace of $\mathcal{H}$.
        \item $E^{\perp_s} = (JE)^\perp$. \\  
        Let $x \in \mathcal{H}$. Then
        $$
			x \in E^{\perp_s} \iff \langle x, Jy \rangle = 0, \forall y \in E \iff x \in (JE)^\perp.
		$$
        \item If $J$ is invertible, then $E^{\perp_s} = (JE)^\perp = J^{-1}(E^\perp)$.
        \\ To this end, note that
		\begin{align*}
			x \in (JE)^\perp 
			&\iff 0= \langle x, Jy \rangle =-\langle Jx, y \rangle,  \,\, \forall y \in E \\
			&\iff Jx \in E^\perp \\
			&\iff x \in J^{-1}(E^\perp).
		\end{align*}
        Hence, when $J$ is invertible, $E^{\perp_s} = (JE)^\perp = J^{-1}(E^\perp)$.
        \item Let $\mathcal{W}$ be a closed linear subspace of $\mathcal{H}$. Then $\mathcal{W}$ is a symplectic subspace if and only if $\mathcal{W}\cap\mathcal{W}^{\perp_s}=\{0\}$. 
    \end{enumerate}
\end{remark}

\begin{thm}\label{thmWinvariantunderJ}
		Let $\mathcal{W}$ be a symplectic subspace of $(\mathcal{H},\langle\cdot,J\cdot\rangle)$. If $\mathcal{W}$ is $J-$invariant and $J^2 = -I$, then $\mathcal{W}^{\perp_s} = \mathcal{W}^\perp$.
	\end{thm}

  \begin{proof}  
  Since $J^2 = -I$, we have $$\mathcal{W} = -J^2(\mathcal{W}) = -J(J\mathcal{W}).$$ Combining the above relation with the invariance of $\mathcal{W}$ under $J$ gives us $\mathcal{W} = J(\mathcal{W})$. Recall from Remark \ref{rem:perpsproperties} that $\mathcal{W}^{\perp_s} = (J\mathcal{W})^\perp$. Then 
  $$\mathcal{W}^{\perp_s} = (J\mathcal{W})^\perp = \mathcal{W}^\perp.$$
	\end{proof}

  \begin{definition}
		Let $E,F \subseteq \mathcal{H}$. Then $E$ and $F$ are \emph{symplectically
			orthogonal to each other} if $\langle x, Jy \rangle = 0$, for all $x \in E$ and $y \in F$. This is equivalent to $E\subseteq F^{\perp_s}$ or $F\subseteq E^{\perp_s}$.
	\end{definition}
	
	\begin{definition}\label{defsytranssyisomorphism}
		A bounded invertible linear transformation between two symplectic Hilbert spaces, $M:(\mathcal{H}_1,\langle\cdot,J_1\cdot\rangle_1)\to
(\mathcal{H}_2,\langle\cdot,J_2\cdot\rangle_2)$ is called \emph{symplectic} if 		$\langle Mx,J_2My\rangle_2=\langle x,J_1y\rangle_1$, for all $x,y \in \mathcal{H}_1$ (or equivalently, $M^{T}J_2M=J_1$).		When $\mathcal{H}_1=\mathcal{H}_2$ we call $M$ a \emph{symplectic operator}. Two symplectic Hilbert spaces are \emph{symplectically isomorphic} if there exists a symplectic transformation between them.
	\end{definition}

We now observe some basic properties we need later of a symplectic transformations as a remark below.
\begin{remark}\label{remsysubspaceequi}
Let $M$ be a symplectic operator on $(\mathcal{H},\langle\cdot,J\cdot\rangle)$.
\begin{enumerate}
\item \label{item:symplecti-image-symplectic}
Let $\mathcal{W}$ be a symplectic subspace of $\mathcal{H}$ and $M$ be a symplectic operator on $\mathcal{H}$.  Then $M(\mathcal{W})$ is a symplectic subspace of $\mathcal{H}$. Since $M$ is invertible, $M(\mathcal{W})$ is a closed subspace of $\mathcal{H}$. Let $0 \neq z \in M(\mathcal{W})$. Then there exists $0 \neq x \in \mathcal{W}$ such that $z = Mx$. Since $\mathcal{W}$ is a symplectic subspace, there exists $y \in \mathcal{W}$ such that $\langle x, Jy \rangle \neq 0$. Therefore, 
    $$\langle Mx, JMy \rangle = \langle x, Jy \rangle \neq 0.$$
\item The bounded inverse $M^{-1}$ is symplectic: multiplying $M^{T}JM=J$ on the left by $M^{-T}$ and on the right by $M^{-1}$ gives $(M^{-1})^{T}JM^{-1}=J$.
\item \label{transposympl}
If in addition, $J^{2}=-I$ (so $J^{-1}=-J$), then $M^{T}$ is symplectic. Indeed, taking inverses in $M^{T}JM=J$ gives $M^{-1}J^{-1}M^{-T}=J^{-1}$, hence $M^{-1}JM^{-T}=J$ and therefore $$MJM^{T}=J \Rightarrow MJ = JM^{-T}.$$ For a general invertible skew-symmetric $J$, one only obtains $MJ^{-1}M^{T}=J^{-1}$, and $M^{T}$ need not be symplectic.
\item Let $E_1,E_2 \subseteq \mathcal{H}$ be symplectically orthogonal to each other. Then $M(E_1)$ and $M(E_2)$ are symplectically orthogonal to each other. Since $E_1$ and $E_2$ are symplectically orthogonal to each other, $\langle x, Jy \rangle = 0$, for all $x \in E_1$ and $y \in E_2$. Since $M$ is symplectic, we have 
$$0 = \langle x, M^TJMy \rangle = \langle Mx, JMy \rangle = \langle x^\prime , J y^\prime \rangle,$$
for all $x^\prime \in M(E_1)$ and $y^\prime \in M(E_2)$. Hence $M(E_1)$ and $M(E_2)$ are symplectically orthogonal to each other.

    \end{enumerate}
	\end{remark}

 The following observation will be useful in the proof of our main theorem. 
  
  \begin{lemma} \label{lemmaEplusEprop}
    Let $(\mathcal{H} \oplus \mathcal{H}, \langle \cdot, J \cdot \rangle)$ be a  symplectic Hilbert space, where $J = \begin{bmatrix}
    0 & I \\ -I & 0
  \end{bmatrix}$ and $\mathcal{W}$ be a subspace of $\mathcal{H}$. Then $\mathcal{W} \oplus \mathcal{W}$ is a $J-$invariant subspace of $\mathcal{H} \oplus \mathcal{H}$.
  \end{lemma}

  \begin{proof}
    Let $x, y \in \mathcal{W} \subseteq \mathcal{H}$. Then $x \oplus y \in \mathcal{W} \oplus \mathcal{W}$, we denote it as $\begin{bmatrix}
        x \\  y 
      \end{bmatrix}$.
    \begin{align*}
      J(x \oplus y) = \begin{bmatrix}
        0 & I \\-I & 0
      \end{bmatrix} \begin{bmatrix}
        x \\  y 
      \end{bmatrix}= \begin{bmatrix}
        y \\  -x 
      \end{bmatrix}= y \oplus (-x) \in \mathcal{W} \oplus \mathcal{W}.
    \end{align*}
    Therefore, $J(\mathcal{W} \oplus \mathcal{W}) \subseteq \mathcal{W} \oplus \mathcal{W}$, that is, $\mathcal{W} \oplus \mathcal{W}$ is a $J-$invariant subspace of $\mathcal{H} \oplus \mathcal{H}$.
  \end{proof}

\subsection{WNF in a symplectic Hilbert Space}
Recall Williamson Normal Form proved in \cite{bv01} and stated in  Theorem \ref{wnfifd}, for positive invertible operators on a real Hilbert space of the form $\mathcal{H}\oplus \mathcal{H}$ with the specific symplectic form given by $J= \big[\begin{smallmatrix}
  0&I\\-I&0
\end{smallmatrix}\big]$. We now generalise this theorem to a symplectic Hilbert space, where the associated operator $J$ satisfies $J^2=-I$, rather than the specific one above.  This generalisation is a minor extension of the main result in \cite[Theorem 4.3]{bv01}. 
\begin{thm}  \label{lem:WNF}
  Let $(\mathcal{H},\omega) $ be a symplectic Hilbert space, where the associated skew-symmetric operator $J$ satisfies $J^{2}=-I$.
If $A$ is a positive and invertible operator on $\mathcal{H}$, then there exists a closed subspace $G \subseteq \mathcal H$, a positive invertible operator $D$ on $G$, and a symplectic operator $M$ on
$\mathcal{H}$, such that
\begin{enumerate}
\renewcommand{\labelenumi}{(\roman{enumi})}
\item $\mathcal H=G {\oplus}J(G)$, is an orthogonal direct sum.
\item If $\Psi:G\oplus G\rightarrow\mathcal H$ is defined by
$\Psi(g,h)=g-Jh$, then
\[
\Psi^TM^TAM\Psi= \begin{bmatrix}
  D & 0 \\
  0 & D
\end{bmatrix}.
\]
\item The map $\Psi$ is orthogonal and symplectic. That is,
\[
\Psi^T\Psi=I_{G\oplus G}, \Psi\Psi^T=I_{\mathcal{H}},\text{ and }\Psi^TJ\Psi = \begin{bmatrix}0&I_G\\-I_G&0\end{bmatrix} =: J_G.
\]
\end{enumerate}
\end{thm}

A proof of the theorem above follows in similar lines to that of \cite[Theorem 4.3]{bv01}. We provide a proof of this theorem in the appendix for completeness.

\section{Williamson Normal Form for Symmetric Operators}
\label{secwnfsymmetric}
In this section we provide a proof of our main result. Recall that the converse part of our main result is proved only for operators with closed range.  However, the uniqueness of the decomposition can be proved without any additional hypothesis. Hence we state and prove the uniqueness result separately first and  move to the proof afterwards.
\subsection{Uniqueness of Williamson Normal Form}
The Williamson normal form is unique whenever it exists for a symmetric operator. The proof below does not use the spectral-multiplicity argument of \cite{bv01}; it reduces uniqueness to orthogonal equivalence via a polar decomposition.
\begin{prop}\label{wnfuniqprop}
Let \(A\) be a bounded symmetric operator on a real symplectic Hilbert space
		\((\mathcal{H}\oplus\mathcal{H}, \langle \cdot, J \cdot \rangle ) \), where $J=\begin{bmatrix}
    0&I\\-I&0
\end{bmatrix}.$   Assume that $A$ admits a Williamson Normal Form, i.e., there exist a bounded
		symplectic operator $M$ on $\mathcal{H} \oplus\mathcal{H} $ and a bounded symmetric
		operator $D$ on $\mathcal{H} $ such that
		\[ M^TAM=\begin{bmatrix}D&0\\0&D\end{bmatrix}.
		\]
		Then $D$ is unique up to orthogonal conjugation. More precisely, if
		\[
		M_i^TAM_i=\operatorname{diag}(D_i,D_i),\qquad i=1,2,
		\]
		are two such representations, then there exists an orthogonal operator
		$U$ on $\mathcal{H} $ such that $U^TD_1U=D_2$.
	\end{prop}
	
	\begin{proof}
		Set $P_i:=\operatorname{diag}(D_i,D_i)$, so that $A=M_i^{-T}P_iM_i^{-1}$.
		Recall from Remark \ref{remsysubspaceequi} that $JM_i^{-T}=M_iJ$, and consequently
		\[
		JA=M_iJP_iM_i^{-1},\qquad i=1,2.
		\]
		It follows that
		\[
		JP_2=S(JP_1)S^{-1},\qquad S:=M_2^{-1}M_1,
		\]
		where $S$ is symplectic.
		Put $K_i:=JP_i$. Since $P_iJ=JP_i$ and $P_i^T=P_i$, we have
		\[
		K_i^T=(JP_i)^T=-P_iJ=-JP_i=-K_i.
		\]
		Thus $K_1,K_2$ are skew-symmetric, satisfying $K_2S=SK_1$.
		Taking transpose, we get $S^TK_2=K_1S^T.$ Multiplying these identities by $S^T$ on the left and by $S$ on
		the right, respectively, yields
		\[
		(S^TS)K_1=S^TK_2S=K_1(S^TS).
		\]

Let $L:=(S^{T}S)^{1/2}$ be the positive square root and set $N:=L^{2}=S^{T}S$.
By the computations above, we have $  NK_1=K_1N,$  and by the continuous functional calculus, $
  LK_1=K_1L.$
Since $S$ and $S^{T}$, are symplectic, so is their product $N$.
Thus $N$ is positive and symplectic. Therefore the square root $L$ is also symplectic:
\[
NJN=J\implies NJ=JN^{-1}\implies LJ=JL^{-1},
\]
 by continuous functional calculus.

Now set $\widetilde{U}:=SL^{-1}.$
Then $\widetilde{U}$ is symplectic, since $S, L^{-1}$ are symplectic. Also, $\widetilde{U}$ is orthogonal, since
\[
  \widetilde{U}^{T}\widetilde{U}=L^{-1}S^{T}SL^{-1}=L^{-1}L^{2}L^{-1}=I.
\]

		As $\widetilde{U}$ is both orthogonal and symplectic,
		\[
		\widetilde{U}^TJ\widetilde{U}=J,\qquad \widetilde{U}^T=\widetilde{U}^{-1},
		\qquad\text{and hence}\qquad \widetilde{U}J=J\widetilde{U}.
		\]
		Using $LK_1=K_1L$, we obtain
		\[
		K_2=SK_1S^{-1}
		=\widetilde{U}LK_1L^{-1}\widetilde{U}^T
		=\widetilde{U}K_1\widetilde{U}^T.
		\]
		Equivalently, $JP_2=\widetilde{U}JP_1\widetilde{U}^T$. Multiplication by $-J$ on the left,
		together with $\widetilde{U}J=J\widetilde{U}$ and $J^2=-I$, now gives
		\[
		P_2=-J\widetilde{U}JP_1\widetilde{U}^T=\widetilde{U}P_1\widetilde{U}^T.
		\]
		Thus,
		\[
		\operatorname{diag}(D_2,D_2)=\widetilde{U}\,\operatorname{diag}(D_1,D_1)\,\widetilde{U}^T.
		\]
		By the cancellation property for orthogonal equivalence of bounded symmetric operators (see \cite[Lemma 4.5]{bv01} for a proof in the case of symmetric operators and \cite[Theorem~1]{KadisonSinger1957} for a proof in the general case), $D_1$ and $D_2$ are orthogonally equivalent. Hence, there is an
		orthogonal operator $U$ on $\mathcal{H} $ satisfying
		\[
		U^TD_1U=D_2,
		\]
		which proves the assertion.
	\end{proof}

\subsection{Proof of the Main Result}
We prove our main theorem in this section.

\begin{proof}[Proof of Theorem \ref{thmwnfgeneralsysubsps}] $(i)$ To prove $(a)$, let $E_D$ be the spectral measure of $D$, and define the subspaces
$$\mathcal{H}_- = E_D((-\infty,0))\mathcal{H}, \quad \mathcal{H}_0 = \ker(D), \quad \mathcal{H}_+ = E_D((0,\infty))\mathcal{H}$$
of $\mathcal{H}$. These are mutually orthogonal subspaces of $\mathcal{H}$ and reduce $D$. Moreover, $\mathcal{H} = \mathcal{H}_- \oplus \mathcal{H}_0 \oplus \mathcal{H}_+$. Recall from Lemma \ref{lemmaEplusEprop} that for any closed subspace $\mathcal{E}$ of $\mathcal{H}$, the doubled space $\mathcal{E} \oplus \mathcal{E}$ is $J-$invariant and hence a symplectic subspace of $\mathcal{H} \oplus \mathcal{H}$. Moreover, from Theorem \ref{thmWinvariantunderJ}, the orthogonal complement and the symplectic orthogonal complement of $J-$invariant subspaces coincide. Therefore, for $ * \in \{ -, 0, +\}, $ the doubled subspaces $\mathcal{H}_* \oplus \mathcal{H}_*$ are closed, $J$-invariant and pairwise symplectically orthogonal symplectic subspaces of $\mathcal{H} \oplus \mathcal{H}$.  

 Recall from Remark \ref{remsysubspaceequi} that the image of a symplectic subspace under any symplectic operator $M$ is again a symplectic subspace. Hence, $M(\mathcal{H}_* \oplus \mathcal{H}_*)$ is a symplectic subspace of $\mathcal{H} \oplus \mathcal{H}$. Define 
 $$\mathcal{W}_*:= M(\mathcal{H}_* \oplus \mathcal{H}_*).$$  Recall from Remark \ref{remsysubspaceequi} that the images of symplectically orthogonal subspaces under a symplectic map are also symplectically orthogonal. Hence, for $* \in \{-,0,+\}, \mathcal{W}_*$  are pairwise symplectically orthogonal symplectic subspaces. Also
\begin{align*}
  \mathcal{W}_- + \mathcal{W}_0 + \mathcal{W}_+ &= M(\mathcal{H}_- \oplus \mathcal{H}_-) + M(\mathcal{H}_0 \oplus \mathcal{H}_0) + M(\mathcal{H}_+ \oplus \mathcal{H}_+) \\
  &=\mathcal{H} \oplus \mathcal{H}.
\end{align*}This proves $(a)$.
\\ (b) Put $P := \begin{bmatrix}
  D & 0 \\
  0 & D
\end{bmatrix}.$ Now for $* \in \{-,0,+\}$, if $x,y \in \mathcal{H}_*$, then $M(x \oplus y ) \in M(\mathcal{H}_* \oplus \mathcal{H}_*) = \mathcal{W}_*$. Hence from Equation \eqref{eqwnfgeneralsysubsps}, it follows that 
$$
    M^TAM(x \oplus y) = P(x \oplus y) \Rightarrow AM(x \oplus y) = M^{-T}P(x \oplus y) $$
    \begin{equation} \label{eq:jamidentity}
        \Rightarrow JAM(x \oplus y) = JM^{-T}P(x \oplus y).
    \end{equation}
Since $M$ is symplectic, we have $M^TJM = J$. Hence $M^{-T} = J^TMJ$ and thus $JM^{-T} = MJ$. Substituting this in Equation \ref{eq:jamidentity}, we have 
$$JAM(x \oplus y) = JM^{-T}P(x \oplus y) = MJP(x \oplus y).$$
Since each doubled spectral subspace $\mathcal{H}_* \oplus \mathcal{H}_*$ is invariant under $JP$, it follows from the above relation that 
$$JAM(x \oplus y) =  MJP(x \oplus y) \in M(\mathcal{H}_* \oplus \mathcal{H}_*) = \mathcal{W}_*$$
$$\Rightarrow JA(\mathcal{W}_*) \subseteq \mathcal{W}_*.$$
Hence, each subspace $\mathcal{W}_* = M(\mathcal{H}_* \oplus \mathcal{H}_*)$ is invariant under $JA, * \in \{-, 0, +\}$. 
\\ (c) For any $0\neq x =y\oplus z\in\mathcal{H}_* \oplus \mathcal{H}_* $ , we have $$\langle AMx,Mx \rangle = \langle Px,x \rangle = \langle Dy,y \rangle + \langle Dz, z \rangle.$$ By spectral theorem, the quantity on the right side above is strictly negative when $x\in \mathcal{H}_- \oplus \mathcal{H}_-$ and
strictly positive when $ x\in \mathcal{H}_+ \oplus \mathcal{H}_+$. Therefore, $A$ is negative definite on $\mathcal{W}_-$ and $A$ is positive definite on $\mathcal{W}_+$. Finally, the invertibility of $M$ gives
$\ker(A) = M(\ker(P)) = M(\ker (D) \oplus \ker(D)) = \mathcal{W}_0$.\\

\noindent $(ii)$ Let
\[
F:\mathcal W_-\oplus\mathcal W_0\oplus\mathcal W_+
\longrightarrow\mathcal H\oplus\mathcal H,\qquad
F(x_-,x_0,x_+)=x_-+x_0+x_+.
\]
Here the domain is the external direct sum of Hilbert spaces. The subspaces span the ambient
space by assumption. Let $x_-+x_0+x_+=0$. Fix $*\in\{-,0,+\}$ and let $y\in\mathcal W_*$.
By pairwise symplectic orthogonality, $\langle x_\bullet,Jy\rangle=0$,
for every $\bullet\ne *$. Hence
\[
\langle x_*,Jy\rangle
=\langle x_-+x_0+x_+,Jy\rangle
=0.
\]
Since $y\in\mathcal W_*$ was arbitrary and the restricted symplectic form
on $\mathcal W_*$ is non-degenerate, we have $x_*=0$, for each $*$. Thus $F$ is a bounded bijection, and its inverse is bounded. Put
\[
J_*:=P_{\mathcal W_*}J|_{\mathcal W_*},\qquad
A_*:=P_{\mathcal W_*}A|_{\mathcal W_*},\qquad *\in\{-,0,+\}.
\]
Now we will prove that the symplectic orthogonality in \textit{(i)(a)} implies,
\[
F^TJF=J_-\oplus J_0\oplus J_+.
\]
To this end, let $x=(x_-,x_0,x_+)$ and $y=(y_-,y_0,y_+)$ belong to
$\mathcal W_-\oplus\mathcal W_0\oplus\mathcal W_+$. By symplectic
orthogonality in \textit{(i)(a)}, $\langle x_*,Jy_\bullet\rangle=0$,
whenever $*\ne\bullet$. Thus
\[
\begin{aligned}
\langle x,F^TJFy\rangle
&=\langle Fx,JFy\rangle
 =\sum_{*,\bullet\in\{-,0,+\}}\langle x_*,Jy_\bullet\rangle\\
&=\sum_{*\in\{-,0,+\}}\langle x_*,Jy_*\rangle
 =\sum_{*\in\{-,0,+\}}\langle x_*,J_*y_*\rangle\\
&=\langle x,(J_-\oplus J_0\oplus J_+)y\rangle.
\end{aligned}
\]
Here the penultimate equality uses $x_*\in\mathcal W_*$ and
$J_*y_*=P_{\mathcal W_*}Jy_*$. Since $x$ and $y$ were arbitrary,
$F^TJF=J_-\oplus J_0\oplus J_+$. Since $F$ and $J$ are boundedly invertible, so is each $J_*$. Moreover,
for $x_*\in\mathcal W_*$ and $y_\bullet\in\mathcal W_\bullet$ with
$*\ne\bullet$, we have
\[
\langle x_*,Ay_\bullet\rangle
=-\langle x_*,J(JAy_\bullet)\rangle=0,
\]
since $JAy_\bullet\in\mathcal W_\bullet$ and the subspaces are pairwise
symplectically orthogonal. Thus, for $x=(x_-,x_0,x_+)$ and
$y=(y_-,y_0,y_+)$, using $A_0=0$ and
$A_*=P_{\mathcal W_*}A|_{\mathcal W_*}$, we obtain
\[
\langle x,F^TAFy\rangle
=\langle Fx,AFy\rangle
=\langle x_-,A_-y_-\rangle+\langle x_+,A_+y_+\rangle.
\]
Consequently, \[F^TAF=A_-\oplus 0_{\mathcal W_0}\oplus A_+.\]
The range of $F^TAF$ is closed since it equals $F^T(\ran A)$. Its
intersection with each summand is the range of the corresponding block, so
$A_-$ and $A_+$ have closed range. These two blocks are self-adjoint and
injective by the sign assumptions in \textit{(i)(c)}, and hence their ranges are also dense.
Thus $-A_-$ and $A_+$ are positive invertible operators on their respective
spaces.

For each $*$, the operator $-J_*^2=J_*^T J_*$ is positive and boundedly
invertible. Define $R_*:=(-J_*^2)^{-1/4}$ by the continuous functional
calculus for $-J_*^2$, and set $J_*':=R_*J_*R_*$. Since the operator
$J_*$ commutes with $(-J_*^2)$, we have $J_*$ commutes with every
polynomial in $-J_*^2$ and hence with $R_*$. Therefore
\[
(J_*')^2=R_*^4J_*^2=(-J_*^2)^{-1}J_*^2=-I_{\mathcal W_*}.
\]
Now we apply Theorem~\ref{lem:WNF} to the positive invertible operators
$-R_-A_-R_-$ and $R_+A_+R_+$ on the spaces with symplectic forms
represented by $J_-'$ and $J_+'$, respectively. This gives closed subspaces
$G_\pm\subseteq\mathcal W_\pm$, positive invertible operators $D_\pm$ on
$G_\pm$, symplectic operators $N_\pm$ on $\mathcal W_\pm$ for the forms
represented by $J_\pm'$, and orthogonal symplectic isomorphisms
$\Psi_\pm:G_\pm\oplus G_\pm\to\mathcal W_\pm$ for those forms.
By Lemma~\ref{lem:bhat-john} applied to $J_0'$, choose an orthogonal
symplectic isomorphism $\Psi_0:G_0\oplus G_0\to\mathcal W_0$ for the
form represented by $J_0'$. Set
\[
 S_\pm:=R_\pm N_\pm\Psi_\pm,\qquad S_0:=R_0\Psi_0.
\]
Since $R_*^T=R_*$ and $R_*J_*R_*=J_*'$, we have
\[
\begin{aligned}
S_\pm^T J_\pm S_\pm
&=\Psi_\pm^T N_\pm^T R_\pm J_\pm R_\pm N_\pm\Psi_\pm\\
&=\Psi_\pm^T N_\pm^T J_\pm' N_\pm\Psi_\pm\\
&=\Psi_\pm^T J_\pm'\Psi_\pm
=J_{G_\pm},
\end{aligned}
\]
where we used that $N_\pm$ is symplectic with respect to $J_\pm'$ and that $\Psi_\pm$
is a symplectic isomorphism for the form represented by $J_\pm'$.
Similarly,
\[
S_0^T J_0 S_0
=\Psi_0^T R_0J_0R_0\Psi_0
=\Psi_0^T J_0'\Psi_0
=J_{G_0}.
\]
Thus $S_*^T J_* S_*=J_{G_*}$ for each $*$, where $J_{G_*}$ is the
standard symplectic operator on $G_*\oplus G_*$. Also,
\[
S_-^TA_-S_-=(-D_-)\oplus(-D_-),\qquad
S_+^TA_+S_+=D_+\oplus D_+,\qquad
S_0^TA_0S_0=0.
\]
Set $\mathcal E:=G_-\oplus G_0\oplus G_+$ and
$D_{\mathcal E}:=(-D_-)\oplus 0_{G_0}\oplus D_+$. Let $\tau$ be the
coordinate rearrangement from $\mathcal E\oplus\mathcal E$ to
$(G_-\oplus G_-)\oplus(G_0\oplus G_0)\oplus(G_+\oplus G_+)$.
The bounded isomorphism $\Psi:=F(S_-\oplus S_0\oplus S_+)\tau$ satisfies
\[
\Psi^T J\Psi=J_{\mathcal E},\qquad
\Psi^T A\Psi=D_{\mathcal E}\oplus D_{\mathcal E}.
\]
Since $\Psi$ is an isomorphism, $\mathcal E$ and $\mathcal H$ have the same
Hilbert space dimension. Choose an orthogonal isomorphism
$U:\mathcal H\to\mathcal E$ and set $M=\Psi(U\oplus U)$ and
$D=U^TD_{\mathcal E}U$. Then $M$ is symplectic and $M^TAM=D\oplus D$.

\noindent $(iii)$ We have proved the uniqueness part in Proposition \ref{wnfuniqprop}.
\end{proof}

\section{Positive Operators and Examples} \label{secwnfpositive}

In this section, we specialize the results of Section~\ref{secwnfsymmetric}
to bounded positive (semidefinite) operators, where the decomposition of
$\mathcal{H}\oplus\mathcal{H}$ into three subspaces collapses to a splitting
into $\ker A$ and $(\ker A)^{\perp_s}$. This yields the infinite-dimensional
counterpart of the Son--Stykel theorem (Theorem~\ref{thmwnfpositivematrix}):
if $A$ admits a Williamson normal form, then $\ker A$ is strongly
symplectic, and conversely a normal form exists when $\operatorname{ran}A$
is closed and $\ker A$ is strongly symplectic
(Theorem~\ref{thmWNFforpositiveoperators}). In the second part of the section
we give examples that illustrate the role of these hypotheses.
\subsection{Williamson normal form for positive operators}
\begin{thm} \label{thmWNFforpositiveoperators}
Let $A$ be a bounded positive operator on the real symplectic Hilbert space $(\mathcal{H} \oplus\mathcal{H}, \langle \cdot, J \cdot \rangle)$, where $J = \begin{bmatrix}
    0 & I \\ -I & 0
\end{bmatrix}$.
\begin{enumerate}
\item[(i)] If there exist a symplectic operator $M$ on $\mathcal{H}\oplus\mathcal{H}$ and a positive operator $D$ on $\mathcal{H}$ such that
\begin{equation}\label{eqwnfpositive}
M^{T}AM = \begin{bmatrix} D & 0 \\ 0 & D \end{bmatrix},
\end{equation}

then $\ker(A)$ is a strongly symplectic subspace of $\mathcal{H}\oplus\mathcal{H}$.
\item[(ii)] Conversely, assume that $\operatorname{ran}A$ is closed and $\ker(A)$ is a strongly symplectic subspace of $\mathcal{H}\oplus\mathcal{H}$. Then there exist a symplectic operator $M$ and a positive operator $D$ such that \eqref{eqwnfpositive} holds. Moreover, $D$ is unique up to conjugation by an orthogonal transformation.
		\end{enumerate}
	\end{thm}
  \begin{proof}

$(i)$ Put $L:=\ker D\oplus\ker D$ and $K:=\ker A=M(L)$. Recall from Lemma \ref{lemmaEplusEprop} that if $\mathcal{W}$ is a closed subspace of $\mathcal{H}$, then $\mathcal{W} \oplus \mathcal{W}$ is a $J-$invariant symplectic subspace. Hence $L$ is a symplectic subspace. Moreover, from Remark \ref{remsysubspaceequi}, we have that the image of a symplectic subspace under a symplectic operator is also a symplectic subspace. Hence $\ker A = M(L)$ is a symplectic subspace. Since $J(L)=L$, $J_L=J|_L$ is invertible. Since $M|_L:L\to K$ is a bounded
isomorphism and $(M|_L)^T J_K(M|_L)=J_L$, it follows that $J_K$ is boundedly invertible and hence, $\ker A$ is a strongly symplectic subspace.

$(ii)$ Put $K:=\ker A$. For $x\in\mathcal H\oplus\mathcal H$ define
$k:=J_K^{-1}P_KJx$. Then $k \in K$ and $P_KJ(x-k)=0$, so $J(x-k) \in K^\perp \implies x - k \in J^{-1}(K^\perp) = -J(K^\perp) = K^{\perp_s}$.
Also, $K\cap K^{\perp_s}=\{0\}$. Thus
\[
\mathcal H\oplus\mathcal H=K\oplus_s K^{\perp_s}.
\]
The subspace $K^{\perp_s}$ is symplectic: a vector in it that is
symplectically orthogonal to $K^{\perp_s}$ is symplectically orthogonal
to the whole space and hence is zero. Also, for $x\in K^{\perp_s}$ and
$k\in K$, we have
$\langle k,J(JAx)\rangle=-\langle Ak,x\rangle=0$.
Thus $K^{\perp_s}$ is $JA$-invariant, and $JA$ vanishes on $K$. Choose
$\mathcal W_-=\{0\}$, $\mathcal W_0=K$, and $\mathcal W_+=K^{\perp_s}$.
For $0\neq x\in\mathcal W_+$, we have
$\langle Ax,x\rangle=\|A^{1/2}x\|^2>0$, since otherwise
$x\in K\cap K^{\perp_s}=\{0\}$.
Hence all the hypotheses of Theorem \ref{thmwnfgeneralsysubsps} hold. Therefore, there exists a symplectic operator $M$ on $\mathcal{H} \oplus \mathcal{H}$ and a symmetric operator $D$ on $\mathcal{H}$ such that $$M^TAM = \begin{bmatrix}
  D & 0 \\
  0 & D
\end{bmatrix}.$$ Moreover, the positivity of $A$ implies that $ \begin{bmatrix}
  D & 0 \\
  0 & D
\end{bmatrix} = M^TAM$ is positive and therefore $D$ is a positive operator on $\mathcal{H}$. Uniqueness follows from Proposition \ref{wnfuniqprop}. 
  \end{proof}

\subsection{Examples}

Example~\ref{wnfifdpositivecounter} shows that a strongly symplectic kernel
alone is insufficient when the range is not closed.
Example~\ref{exnonJinvariant} illustrates that a strongly symplectic kernel
need not be $J$-invariant, and Example~\ref{exnonclosed} shows that a normal
form can exist with non-closed range. Example~\ref{exweak-kernel} shows that
even when the range is closed, a symplectic kernel may fail to be strongly
symplectic.

Example~\ref{wnfifdpositivecounter} is motivated by \cite[Example in page 4346]{Nam2016-ps}. It
 is an injective positive operator with non-closed range.
The idea behind it is the following. If $A=M^{T}\begin{bmatrix}
    D & 0 \\ 0 & D
\end{bmatrix}M$ with $M$ symplectic, then $JA$ is similar to $J\begin{bmatrix}
    D & 0 \\ 0 & D
\end{bmatrix}$, so $-(JA)^{2}$ is similar to
$\operatorname{diag}(D^{2},D^{2})$. Thus any operator admitting a Williamson normal form carries a
spectral constraint: $-(JA)^{2}$ has its spectral properties as those of $D^{2}$. We choose $A$ so that $-(JA)^{2}$
is compact, which forces $D$, and hence $A=M^{T}\begin{bmatrix}
    D & 0 \\ 0 & D
\end{bmatrix}M$, to be compact.

\begin{example} \label{wnfifdpositivecounter}
		Let $\mathcal{H} = \ell^2(\mathbb{N})$. Consider the operator $A$ on
		$\mathcal{H} \oplus \mathcal{H}$ given by
		\begin{equation}
			A :=
			\begin{bmatrix}
				I & B \\
				B & I
			\end{bmatrix},
		\end{equation}
		where $B$ is the bounded diagonal operator on $\mathcal{H}$ defined by
		\[
		B(x(1), x(2), \dots) := \bigl(0,\, \tfrac12 x(2),\,
		\dots,\,(1-\tfrac1n)\,x(n),\,\dots\bigr).
		\]
	\end{example}
	\noindent The operator $A$ is bounded, positive and injective; its spectrum is
	\[
	\sigma(A) = \{0\} \cup \{\tfrac1n : n\in\mathbb{N}\}
	\cup \{2\} \cup \{2-\tfrac1n : n\in\mathbb{N}\}.
	\]
	\noindent Hence $\ker A = \{0\}$ is trivially a $J$-invariant symplectic subspace.
	Suppose, for contradiction, that there exist a symplectic operator $M$
	on $\mathcal{H}\oplus\mathcal{H}$ and a positive operator $D$ on $\mathcal{H}$ with
	\begin{equation}\label{eqexwnf}
		A = M^{T}
		\begin{bmatrix} D & 0 \\ 0 & D \end{bmatrix}
		M = M^{T} P M,\qquad P := \operatorname{diag}(D,D).
	\end{equation}
	\noindent Then $D$ is injective because $P = (M^{T})^{-1} A M^{-1}$ and $A$ is injective.
	Substituting \eqref{eqexwnf} into $JA$ gives
	\[
	JA = J(M^{T}PM) = (JM^{T})PM = M^{-1}JP M,
	\]
	so $JA$ is similar to $JP$. Consequently $(JA)^{2}$ is similar to $(JP)^{2}$.
	Computing the two squares:
	\[
	(JP)^{2} =
	\left(
	\begin{bmatrix} 0 & I \\ -I & 0 \end{bmatrix}
	\begin{bmatrix} D & 0 \\ 0 & D \end{bmatrix}
	\right)^{\!2}
	= \begin{bmatrix} -D^{2} & 0 \\ 0 & -D^{2} \end{bmatrix},
	\]
	\[
	(JA)^{2} =
	\begin{bmatrix} B & I \\ -I & -B \end{bmatrix}^{2}
	= \begin{bmatrix} B^{2}-I & 0 \\ 0 & B^{2}-I \end{bmatrix}.
	\]

	\noindent Hence $\operatorname{diag}(-D^{2},-D^{2})$ is similar to $\operatorname{diag}(B^{2}-I,B^{2}-I)$.

	\noindent The operator $B$ is diagonal with simple eigenvalues $1-\tfrac1n$, $n\ge2$, and
	$0$ is an eigenvalue of multiplicity one. Therefore $I-B^{2}$ is diagonal with
	simple eigenvalues
	\[
	1 - \Bigl(1-\frac1n\Bigr)^{2}
	= \frac{2}{n} - \frac{1}{n^{2}} \qquad (n\ge2),
	\]
	and the eigenvalue $1$ for the basis vector $e_{1}$. Thus the spectrum of $I-B^{2}$ consists of these eigenvalues, their limit point $0$, and the
	isolated eigenvalue $1$. A diagonal operator on $\ell^{2}$ whose diagonal entries tend to $0$ is compact (it is the norm limit of its finite‑rank truncations), and
	adding a finite‑rank part (the eigenvalue $1$ with finite multiplicity) preserves compactness; hence $I-B^{2}$ is compact.

	\noindent Since similarity preserves compactness, $\operatorname{diag}(D^{2},D^{2})$ is compact. Its compression to either coordinate summand is $D^{2}$, so $D^{2}$ is compact. For a positive operator, compactness of the square implies compactness of the operator itself
	(since $D = \sqrt{D^{2}}$ and the square‑root of a compact positive operator is compact). Thus $D$ is compact, making $\operatorname{diag}(D,D)$ compact, and
	therefore $A = M^{T}\operatorname{diag}(D,D)M$ is compact.
	
	\noindent But a compact operator on an infinite‑dimensional Hilbert space can only have $0$
	as an accumulation point of its spectrum, whereas we have seen that $\sigma(A)$ accumulates at $2$. This contradiction shows that $A$ does \emph{not} admit a Williamson normal form, even though $\ker A=\{0\}$ is strongly symplectic. This example shows that the closed-range hypothesis in
Theorem~\ref{thmWNFforpositiveoperators}(ii) cannot be omitted while retaining only strong symplecticity of the kernel.

The next example shows that a strongly symplectic kernel need not be
$J$-invariant. In this finite-dimensional example, the kernel is strongly
symplectic because it is symplectic.

	\begin{example}\label{exnonJinvariant} ($J-$invariance of the kernel is not necessary) \\
		Consider the symplectic Hilbert space $(\mathbb R^4, \langle \cdot, J \cdot \rangle)$, where $J = \begin{bmatrix}
			0 & I \\-I & 0
		\end{bmatrix}$. Let
		\[
		P=D\oplus D,\qquad \text{where } D=\operatorname{diag}(0,1),
		\]and choose the symplectic matrix 
		\[
		M=\begin{bmatrix}I&0\\ C&I\end{bmatrix},
		\qquad \text{where }
		C=\begin{bmatrix}0&1\\1&0\end{bmatrix}.
		\]Define \(A=M^{-T}PM^{-1}\). Then
		\[
		M^TAM=P,
		\]so \(A\) has Williamson normal form. But
		\[
		\ker A=M(\ker P)
		=\operatorname{span}\{(1,0,0,1), (0,0,1,0)\},
		\]which is symplectic but not \(J\)-invariant since \(J(1,0,0,1) = (0,1,-1,0)\) is not in this kernel. 
	\end{example}

The next example is a diagonal operator $A=\operatorname{diag}(D,D)$ with $D$ injective and
compact, so $\operatorname{ran}A$ is not closed, and it admits a normal form trivially, with
$M=I$. Comparing it with Example~\ref{wnfifdpositivecounter} is instructive: both operators
are injective with non-closed range, yet only the second admits a normal form. Hence closed
range is not the sharp dividing line, and the spectral obstruction exhibited in
Example~\ref{wnfifdpositivecounter} is what a characterization in the non-closed-range case
must capture.
    
	\begin{example}\label{exnonclosed} (Closedness of range is not necessary) \\
		Consider the symplectic Hilbert space $(\mathcal{H} \oplus \mathcal{H}, \langle \cdot, J \cdot \rangle)$, where $\mathcal{H} = \ell^2(\mathbb{N}), J = \begin{bmatrix}
			0 & I \\ -I & 0
		\end{bmatrix}$. Let $\{e_1, e_2, \cdots \}$ be the standard orthonormal basis of $\mathcal{H}$. Define the operator $A$ on $\mathcal{H} \oplus \mathcal{H}$ by $$A=\begin{bmatrix}D&0\\0&D\end{bmatrix},$$ 
		where the operator $D$ on $\mathcal{H}$ is defined as $De_n=\frac1n e_n$. Then \(A\) already has Williamson normal form with \(M=I\), while \(\operatorname{ran}D\), hence \(\operatorname{ran}A\), is not closed. Therefore closed range is not necessary for existence of a Williamson normal form. 
	\end{example}

\begin{example}\label{exweak-kernel}
Let $\mathcal H=\ell^2(\mathbb N;\mathbb R^2)$, and write
$q_{j,n}$ and $p_{j,n}$ for the standard orthonormal basis vectors of the
first and second copies of $\mathcal H$, respectively, where $j=1,2$ and
$n\in\mathbb N$. Thus $Jq_{j,n}=-p_{j,n}$ and $Jp_{j,n}=q_{j,n}$.
Put $\varepsilon_n=1/(n+1)$ and
\[
v_n=\varepsilon_n p_{1,n}+\sqrt{1-\varepsilon_n^2}\,q_{2,n},\qquad
K_n=\operatorname{span}\{q_{1,n},v_n\}.
\]
Let $K$ be the closed orthogonal direct sum of the $K_n$. In the
orthonormal basis $(q_{1,n},v_n)$ of $K_n$, the compression of $J$ to
$K_n$ has matrix
\[
\begin{bmatrix}0&\varepsilon_n\\-\varepsilon_n&0\end{bmatrix}.
\]
The four-dimensional spaces containing the respective $K_n$ are mutually
orthogonal and $J$-invariant. Therefore $J_K=P_KJ|_K$ is the direct sum of
these matrices. It is injective, so $K$ is symplectic, but
$\|J_K q_{1,n}\|=\varepsilon_n\to 0$, so $K$ is not strongly symplectic.
The positive operator $A=P_{K^\perp}$ has kernel $K$ and closed range
$K^\perp$. By Theorem~\ref{thmWNFforpositiveoperators}(i), it does not
admit a Williamson normal form.
\end{example}

\section{A Dynamical Characterisation of Williamson Normal Form}
\label{sec:dynamical-wnf}

The preceding results characterise the existence of Williamson normal
form through a symplectic decomposition, with a closed-range hypothesis
in the converse direction. We now give a characterisation in terms of
the Hamiltonian evolution associated with $A$. 
Throughout this section, let $\mathcal H$ be a real separable Hilbert
space and put
\[
J=\begin{bmatrix}0&I\\-I&0\end{bmatrix}.
\]
For a bounded symmetric operator $A$ on $\mathcal H\oplus\mathcal H$,
the Hamiltonian equation
\[
\frac{d}{dt}x(t)=JAx(t)
\]
has the solution $x(t)=T(t)x(0)$, where
\[
T(t):=e^{tJA},\qquad t\in\mathbb R.
\]
Since $JA$ is bounded, its exponential satisfies
\[
T(t+s)=T(t)T(s),\qquad T(t)^{-1}=T(-t),
\]
and
\[
\|T(t+h)-T(t)\|
\leq \|T(t)\|\bigl(e^{|h|\|JA\|}-1\bigr)
\longrightarrow 0
\qquad(h\to0).
\]
Thus $T(t)$ is a norm-continuous one-parameter group of bounded invertible
operators. Now we will see that $T(t)$ is a group of symplectic operators.
Note first that
\[
(JA)^TJ+J(JA)=0,
\]
so we have
\[
\frac{d}{dt}\bigl(T(t)^TJT(t)\bigr)=0.
\]
Hence $T(t)^TJT(t)$ is constant in $t$.
Evaluating at $t=0$ and using $T(0)=I$, we obtain
\[
T(t)^TJT(t)=J
\qquad(t\in\mathbb R).
\]
Hence each $T(t)$ is symplectic, and $\{T(t):t\in\mathbb R\}$
is a norm-continuous one-parameter group of symplectic operators.

The existence of an equivalent invariant inner product in the following
lemma is a consequence of Sz.-Nagy's unitarisation theorem
\cite[Theorem~10.5.4]{davies2007linear}. For completeness, we give
a direct proof for real Hilbert spaces in
Appendix~\ref{app:invariant-inner-product}. The proof also yields the
stated bounds on the operator representing the invariant inner product.

\begin{lemma}[An invariant positive inner product]
\label{lem:invariant-inner-product}
Let $\mathcal K$ be a real separable Hilbert space and let
$\{T(t):t\in\mathbb R\}$ be a norm-continuous one-parameter group of
bounded operators on $\mathcal K$. Suppose that
\[
C:=\sup_{t\in\mathbb R}\|T(t)\|<\infty.
\]
Then there exists a bounded positive invertible operator $G$ on
$\mathcal K$ such that
\[
C^{-2}I\leq G\leq C^2I,
\qquad
T(t)^TGT(t)=G
\quad(t\in\mathbb R).
\]
\end{lemma}

We next consider orthosymplectic diagonalisation.
Son, Absil, Gao, and Stykel
\cite[Proposition~3.7]{son_absil_gao_stykel2021}
prove that every Williamson diagonaliser of a symmetric positive-definite
skew-Hamiltonian matrix is orthosymplectic.
For a symmetric matrix $C$, the skew-Hamiltonian condition
$C^TJ=JC$ is precisely $CJ=JC$.
Applying their result to $C+cI$, where $c>\|C\|$, and then subtracting
$cI$ after orthosymplectic diagonalisation gives the corresponding
existence result for arbitrary symmetric matrices commuting with $J$.

For Gaussian covariance matrices, the corresponding characterisation
appears in John, Mishra, and Guha
\cite[Theorem~III.3]{john_mishra_guha2025pun}.
There, commutation of the covariance matrix with $J$ characterises
passive unitary normalisability.
The relationship with orthosymplectic Williamson diagonalisation is
also discussed in Theorem~3.3 and Remark~3.4 of the expanded
arXiv version of that article.
We use the following Hilbert space version.

\begin{lemma}[Orthogonal Williamson normal form]
\label{lem:orthogonal-wnf}
Let $C$ be a bounded symmetric operator on
$\mathcal H\oplus\mathcal H$.
Then $CJ=JC$ if and only if there exist an orthogonal symplectic
operator $U$ on $\mathcal H\oplus\mathcal H$ and a bounded symmetric
operator $D$ on $\mathcal H$ such that
\[
U^TCU=D\oplus D.
\]
\end{lemma}

\begin{proof}
Suppose first that $CJ=JC$.
Choose $c>\|C\|$ and put $B:=C+cI$.
Then $B$ is positive and invertible, and $BJ=JB$.
By Theorem~\ref{wnfifd}, there exist a symplectic operator $M$ and
a positive invertible operator $E$ on $\mathcal H$ such that
\[
M^TBM=P,\qquad P:=E\oplus E.
\]
Consequently,
\[
JB=M(JP)M^{-1}.
\]
Both $JB$ and $JP$ are skew-symmetric, since $B$ and $P$ commute
with $J$. Put $K_1:=JP$ and $K_2:=JB$.
Then
\[
K_2M=MK_1.
\]
Taking transposes and using skew-symmetry gives
\[
M^TK_2=K_1M^T.
\]
It follows that
\[
(M^TM)K_1=M^TK_2M=K_1(M^TM).
\]
Therefore $L:=(M^TM)^{1/2}$ commutes with $K_1$, by the continuous
functional calculus for the positive operator $M^TM$.
Consider the polar decomposition $M=UL$.
As established in the proof of Proposition~\ref{wnfuniqprop},
both $U$ and $L$ are symplectic, and $U$ is orthogonal.
Hence $UJ=JU$.
We obtain
\[
\begin{aligned}
JB
&=UL(JP)L^{-1}U^T\\
&=U(JP)U^T\\
&=JUPU^T.
\end{aligned}
\]
Thus $B=UPU^T$, and consequently
\[
U^TCU
=P-cI
=(E-cI)\oplus(E-cI).
\]
Taking $D:=E-cI$ proves this implication.

Conversely, suppose that $U^TCU=D\oplus D$, where $U$ is orthogonal
and symplectic.
Then $UJ=JU$.
Since $D\oplus D$ also commutes with $J$, the identity
\[
C=U(D\oplus D)U^T
\]
gives $CJ=JC$.
\end{proof}

\begin{thm}[Dynamical characterisation]
\label{thm:dynamical-wnf}
Let $A$ be a bounded symmetric operator on
$\mathcal H\oplus\mathcal H$.
The following conditions are equivalent.
\begin{enumerate}
\item[(i)]
There exist a bounded symplectic operator $M$ on
$\mathcal H\oplus\mathcal H$ and a bounded symmetric operator $D$
on $\mathcal H$ such that
\[
M^TAM=D\oplus D.
\]

\item[(ii)]
The Hamiltonian group generated by $JA$ is uniformly bounded, that is,
\[
\sup_{t\in\mathbb R}\|e^{tJA}\|<\infty.
\]
\end{enumerate}
\end{thm}

\begin{proof}
Suppose first that $M^TAM=P:=D\oplus D$. Since $M$ is symplectic,
\[
JA=M(JP)M^{-1},
\qquad
e^{tJA}=M e^{tJP}M^{-1}.
\]
Since $P$ is symmetric and commutes with $J$, we have
$(JP)^T=-JP$. Hence $e^{tJP}$ is orthogonal for every $t\in\mathbb R$,
and consequently
\[
\sup_{t\in\mathbb R}\|e^{tJA}\|
\leq \|M\|\,\|M^{-1}\|.
\]

Conversely, suppose that $T(t):=e^{tJA}$ is uniformly bounded.
By Lemma~\ref{lem:invariant-inner-product}, there exists a bounded
positive invertible operator $G$ such that $T(t)^TGT(t)=G$ for every
$t\in\mathbb R$. Differentiating at $t=0$, we obtain $(JA)^TG+G(JA)=0$ which is same as
\begin{equation}
\label{eq:differential-identity}
GJA=AJG
\end{equation}
By Theorem~\ref{wnfifd} applied to $G$, there exist a symplectic
operator $S$ and a positive invertible operator $E$ on $\mathcal H$
such that
\[
S^TGS=Q,\qquad Q:=E\oplus E.
\]
Then \eqref{eq:differential-identity} implies \begin{align*}
    S^{-T}QS^{-1}JA&=AJS^{-T}QS^{-1}\\
    \Rightarrow S^{-T}QJS^{T}A&=ASJQS^{-1}\\
    \Rightarrow QJS^{T}AS&=S^TASJQ
\end{align*}
Since $Q := E \oplus E$ commutes with $J$, we see that $S^TAS$ commutes with $JQ$ and hence, it also commutes with $(JQ)^{2} = J^{2}Q^{2} = -Q^{2}$. Since $Q$ is positive, $S^{T}AS$ commutes with $Q$. Hence
\begin{align*}
    J(S^{T}AS)Q &= (JQ)(S^{T}AS) = (S^{T}AS)(JQ) = (S^{T}AS)JQ \\
    &\implies J(S^{T}AS) = (S^{T}AS)J,
\end{align*}
$\Rightarrow S^TAS$ commutes with $J$. Since $S^TAS$ is a symmetric operator, by Lemma~\ref{lem:orthogonal-wnf}, there exist an orthogonal symplectic
operator $U$ and a bounded symmetric operator $D$ on $\mathcal H$
such that $U^T(S^TAS)U=D\oplus D$. Taking $M:=SU$, we obtain a symplectic
operator satisfying
\[
M^TAM=U^TS^TASU=D\oplus D.
\]
\end{proof}

\begin{remark}[An equivalent operator equation]
\label{rem:invariant-positive-form}
Theorem~\ref{thm:dynamical-wnf} and
Lemma~\ref{lem:invariant-inner-product} also give the equivalence:
\[
\begin{aligned} 
&\text{A symmetric operator } A\text{ admits Williamson normal form}\\
&\Longleftrightarrow
\text{there exists a bounded positive invertible }G
\text{ satisfying } GJA= AJG.
\end{aligned}
\]

\end{remark}

The dynamical characterisation also explains the different behaviour
of the two injective positive operators with non-closed range
considered in Examples~\ref{wnfifdpositivecounter}
and~\ref{exnonclosed}.
For the operator in Example~\ref{exnonclosed},
\[
A=D\oplus D,\qquad De_n=\frac1n e_n,
\]
the Hamiltonian group is orthogonal.
Thus
\[
\|e^{tJA}\|=1
\qquad(t\in\mathbb R),
\]
even though $\operatorname{ran}A$ is not closed. Now consider the operator in Example~\ref{wnfifdpositivecounter},
\[
A=\begin{bmatrix}I&B\\B&I\end{bmatrix},
\qquad
Be_n=b_ne_n,\qquad b_n=1-\frac1n.
\]
The subspace spanned by $(e_n,0)$ and $(0,e_n)$ is invariant under
$JA$.
The restriction of $JA$ to this subspace has matrix
\[
K_n=
\begin{bmatrix}
b_n&1\\
-1&-b_n
\end{bmatrix}.
\]
Writing $\omega_n:=\sqrt{1-b_n^2}$, we have
\[
K_n^2=-\omega_n^2I,
\qquad
e^{tK_n}
=\cos(\omega_nt)I
+\frac{\sin(\omega_nt)}{\omega_n}K_n.
\]
Since the singular values of $K_n$ are $1+b_n$ and $1-b_n$,
we have $\|K_n\|=1+b_n$.
At $t_n:=\pi/(2\omega_n)$, it follows that
\[
\|e^{t_nJA}\|
\geq \|e^{t_nK_n}\|
=\frac{\|K_n\|}{\omega_n}
=\frac{1+b_n}{\sqrt{1-b_n^2}}\\
=\sqrt{2n-1}.
\]

Hence
\[
\sup_{t\in\mathbb R}\|e^{tJA}\|=\infty.
\]
Theorem~\ref{thm:dynamical-wnf} therefore gives another proof that
this operator does not admit Williamson normal form.

For operators with closed range,
Theorem~\ref{thmwnfgeneralsysubsps} and
Theorem~\ref{thm:dynamical-wnf} show that the geometric
characterisation established earlier is equivalent to uniform
boundedness of the Hamiltonian group.

\subsection{Relation with earlier work}

\label{rem:dynamical-wnf-earlier-work}
In finite dimensions, Theorem~\ref{thm:dynamical-wnf} follows from
the classification of real quadratic Hamiltonians recorded by Arnold
\cite[Appendix~6, \S\S\,A--B, pp.~381--382]{arnold1989mechanics}.
Indeed, the group $\{e^{tJA}:t\in\mathbb R\}$ is uniformly bounded
if and only if $JA$ is diagonalisable over $\mathbb C$ and its spectrum
is contained in $i\mathbb R$. For such a matrix, the only blocks in
Arnold's list are signed harmonic oscillators and zero blocks.
Thus, after a symplectic rescaling of the oscillator coordinates,
the Hamiltonian takes the form
\[
H(q,p)=\frac12\sum_{j=1}^{n}d_j(q_j^2+p_j^2),
\qquad d_j\in\mathbb R.
\]
This is precisely Williamson normal form with
$D=\operatorname{diag}(d_1,\ldots,d_n)$. Rossignoli and Kowalski
make the connection with dynamical stability explicit in
\cite[\S\,II.A, following~(7), and \S\,II.B, (13) and the paragraph
preceding~(14)]{rossignoli_kowalski2009}. Their description includes
positive, negative, and zero values of $d_j$.

In infinite dimensions, Cook \cite[Theorem, p.~344]{cook1966hilbertian}
proved that a stable amenable group of symplectic transformations admits
a complex Hilbert space structure for which the group is unitary and
the imaginary part of the inner product is the given symplectic form.
The Hamiltonian group $\{e^{tJA}:t\in\mathbb R\}$ is abelian, and on
the standard symplectic Hilbert space Cook's stability condition is
equivalent to uniform boundedness
\cite[Definition~3 and Lemma~1, p.~341]{cook1966hilbertian}.
Cook also interpreted his result for time translations as a
decomposition into a direct integral of harmonic oscillators
\cite[p.~339]{cook1966hilbertian}.

Segal gave a symplectic conjugacy formulation
\cite[\S\,III.B, Corollary~2, p.~9]{segal1966conjugacy}, from which
one can deduce the converse in Theorem~\ref{thm:dynamical-wnf}.
Indeed, the use of Lemma~\ref{lem:invariant-inner-product} gives an equivalent
invariant inner product for the uniformly bounded Hamiltonian group.
Segal's corollary then gives a symplectic operator $S$ such that
$S^{-1}e^{tJA}S$ is orthogonal for every $t$. Writing $C=S^TAS$,
we see that the generator $JC$ is skew-symmetric, so $CJ=JC$.
Lemma~\ref{lem:orthogonal-wnf} now gives the required doubled form.
Our proof proceeds by applying Williamson theorem to the invariant
positive invertible operator $G$.

\subsubsection{An alternate proof of the main theorem}

\label{rem:geometric-converse-via-dynamics}

We give a sketch of another proof of the converse part in our main theorem. 
Theorem~\ref{thm:dynamical-wnf} gives another proof of the converse in
Theorem~\ref{thmwnfgeneralsysubsps}(ii). Under its hypotheses, write
$x=x_-+x_0+x_+$ according to the given symplectic decomposition and put
\[
\|x\|_*^2
:=-\langle Ax_-,x_-\rangle+\|x_0\|^2+\langle Ax_+,x_+\rangle.
\]
As shown in the proof of part~(ii), the closed-range hypothesis implies
that the compressions of $-A$ to $\mathcal W_-$ and of $A$ to
$\mathcal W_+$ are positive and boundedly invertible. Since the addition
map from the external Hilbert direct sum onto $\mathcal H\oplus\mathcal H$
is a bounded isomorphism, $\|\cdot\|_*$ is equivalent to the original
Hilbert norm.

Now let $T(t)=e^{tJA}$. Each $\mathcal W_*$ is invariant under $JA$ and
hence under $T(t)$, and $T(t)$ fixes $\mathcal W_0=\ker A$ pointwise.
Moreover, $(JA)^TA+A(JA)=0$ gives $T(t)^TAT(t)=A$. Thus each term in
the definition of $\|x\|_*^2$ is conserved, so
\[
\|T(t)x\|_*=\|x\|_*
\qquad(t\in\mathbb R).
\]
Equivalence of the two norms gives
$\sup_{t\in\mathbb R}\|T(t)\|<\infty$. By
Theorem~\ref{thm:dynamical-wnf}, $A$ admits Williamson normal form.

 \section{Concluding Discussion}\label{secconclusion}

We have established an infinite-dimensional analogue of Mishra's characterization of
symmetric matrices admitting a Williamson normal form. Our main result,
Theorem~\ref{thmwnfgeneralsysubsps}, treats bounded symmetric operators on
$\mathcal{H}\oplus\mathcal{H}$ and identifies necessary conditions for the existence of a
normal form $M^{T}AM=D\oplus D$, namely a decomposition of $\mathcal{H}\oplus\mathcal{H}$
into three pairwise symplectically orthogonal, $JA$-invariant symplectic subspaces
$\mathcal{W}_-,\mathcal{W}_0,\mathcal{W}_+$ on which $A$ is respectively negative definite, zero, and positive definite. When $\operatorname{ran}A$ is closed,
these conditions are also sufficient, and Proposition~\ref{wnfuniqprop} shows that
$D$ is unique up to orthogonal conjugation.

Section~\ref{secwnfpositive} specializes these results to bounded positive
semidefinite operators. When the kernel is strongly symplectic, the
three-subspace decomposition reduces to the pair $(\ker A,(\ker A)^{\perp_s})$.
For operators with closed range, Theorem~\ref{thmWNFforpositiveoperators}
gives the infinite-dimensional counterpart of the Jain-Mishra, and Son--Stykel theorem:
a Williamson normal form exists if and only if the kernel is strongly
symplectic. In finite dimensions, every symplectic subspace is strongly
symplectic. Example~\ref{exweak-kernel} shows that this distinction is
essential in infinite dimensions, even for an orthogonal projection.

Theorem \ref{thm:dynamical-wnf} removes the closed-range hypothesis entirely by characterizing Williamson normal form in terms of the Hamiltonian evolution associated with $A$. It states that a bounded symmetric operator $A$ admits a normal form if and only if the one-parameter group $\{e^{tJA} : t \in \mathbb{R}\}$ is uniformly bounded (equivalently, if there exists a bounded positive invertible operator $G$ satisfying $GJA = AJG$). This dynamical criterion explains why two injective positive operators with non-closed range can behave oppositely—producing an unbounded Hamiltonian group in Example \ref{wnfifdpositivecounter} (no normal form) while generating an orthogonal group in Example \ref{exnonclosed} (trivial normal form).

Several further natural questions remain open.

\begin{enumerate}
	\item The present work deals exclusively with bounded operators. Extending the
	theory to unbounded symmetric operators on symplectic Hilbert spaces would be
	important for applications to differential operators and to continuous-variable
	quantum systems with unbounded Hamiltonians.
	
	\item Our normal-form results use the standard symplectic form
	\(J_0=\begin{bmatrix}0&I\\-I&0\end{bmatrix}\). For an arbitrary bounded invertible
	skew-symmetric operator \(J\), a bounded invertible operator \(S\) with
	\(S^TJS=J_0\) is obtained from \cite[Theorem 3.4]{bv01} by rescaling its positive
	block. The results therefore apply to \(S^TAS\), with their hypotheses imposed in
	these standard coordinates. Extending the theory to weak symplectic forms, where
	\(J\) is injective but not boundedly invertible, remains a different problem.
	
	\item In infinite-dimensional quantum information theory, bounded positive operators
	arise naturally in the description of Gaussian structures beyond the standard
	covariance operators of infinite-mode bosonic Gaussian states. In particular, noise
	operators for Gaussian channels are not invertible in general.
	Theorem~\ref{thmWNFforpositiveoperators} provides Williamson normal form for such positive operators when their range is closed,and their kernel is strongly symplectic.
	This suggests a natural framework for investigating when degenerate noise operators
	arising in these settings admit a symplectic normal form, and for understanding the
	implications of this structure for infinite-dimensional Gaussian channels and
	related quantum-information quantities.
	
	\item Proposition~\ref{wnfuniqprop} makes
	\(\sigma_{\mathrm{sy}}(A):=\sigma(D)\) well-defined for every bounded symmetric
	operator \(A\) admitting a Williamson normal form. The finite-dimensional symmetric
	case was already treated in \cite{hkm01}. Whether the interlacing and spectral
	approximation results of \cite{tcjvbkatp,vbkatp} extend to this infinite-dimensional symmetric setting requires separate proofs, especially for
operators with non-closed range.
\end{enumerate}
  \section*{Acknowledgments}
	The authors thank Dr. Sumesh K. for his valuable suggestions, which helped fix the gaps in an earlier version of this article. The authors also thank Harikrishnan T. U. for his help with formatting a preliminary version of this article. AT carried out this work during her doctoral studies at CUSAT and her research visits to IIT Madras and ISI Bangalore. She gratefully acknowledges these institutions for their support, particularly Dr. Sumesh K., IIT Madras, for financial support through Project Nos. SB22231267MAETWO008573 and RF25260629MARFER008769, and Prof. B. V. Rajarama Bhat, Indian Statistical Institute, Bangalore, for financial support through the J. C. Bose Fellowship (Project No. JBR/2021/000024).

\section*{Use of artificial intelligence}
This article builds on the doctoral thesis of AT \cite{atthesis}, submitted on 31 December 2025, in which AI assistance was limited to language and grammar. In preparing this article, we used OpenAI's ChatGPT to remove the $J$-invariance assumption in the thesis version, and develop the Example \ref{exweak-kernel}. ChatGPT also suggested an initial proof of the dynamical characterisation and identified the relevant results of Cook and Segal. We subsequently reworked the argument. We also used ChatGPT to review drafts and improve the exposition. We take full responsibility for the mathematical arguments, citations, and final text.

\appendix 

\section{Proof of WNF for Positive Invertible Operators on Symplectic Hilbert Spaces} \label{secappendix}

Let us first recall \cite[Theorem 3.4]{bv01}. Applied to $-B$, it states that for every skew-symmetric invertible operator $B$ on a real Hilbert space $\mathcal{H}$, there exists a real Hilbert space \(K\), a positive invertible operator \(Q\) on $K$, and an orthogonal isomorphism \(W:\mathcal H\to K\oplus K\) satisfying
\begin{equation}
  \label{eq:bhat-john} WBW^T=\begin{bmatrix}0&Q\\-Q&0\end{bmatrix}.
\end{equation}
We will now identify $K$ with the subspace \(G:=W^T(K\oplus\{0\})\) of $\mathcal{H}$, in the lemma below. 
\begin{lemma}\label{lem:bhat-john}
  Let $B$ be a bounded, invertible skew-symmetric operator on a real Hilbert space $\mathcal{H}$. Then there exist a closed subspace $G$ of $\mathcal H$,
a positive invertible operator $P$ on $G$, and an orthogonal isomorphism
$V:\mathcal H\rightarrow G\oplus G$, such that
\begin{equation}
  \label{eq:bhat-john-lem}
  Vg=(g,0), \forall g\in G, \text{ and } VBV^T=\begin{bmatrix}0&P\\-P&0\end{bmatrix}.
\end{equation}
In particular, if $B$ is an orthogonal operator (i.e., $BB^T=B^TB=I$), then $P=I_G$, the identity operator on $G$.
\end{lemma}
\begin{proof} Choose $K$, $Q$, and $W$ as in \eqref{eq:bhat-john}. Define
\[G:= W^T(K\oplus\{0\})\subseteq\mathcal H,
\] and \[
O:K\longrightarrow G\text{ by } Ok:=W^T(k,0), ~~ \forall k\in K.\] Since $W^T$ is an orthogonal isomorphism, $G$ is closed and $O$ is an orthogonal isomorphism. Now define \(V:\mathcal H\to G\oplus G\) by $V:=(O\oplus O)W$. Then $V$ is orthogonal and for \(g=Ok\in G\), we have
\[
Vg=(O\oplus O)W W^T(k,0)
=(Ok,0)=(g,0),
\] and
\[
VBV^T
=(O\oplus O)
\begin{bmatrix}0&Q\\-Q&0\end{bmatrix}
(O^T\oplus O^T)
=\begin{bmatrix}0&P\\-P&0\end{bmatrix},
\] where $P:=OQO^T$ is positive and invertible, completing the proof.
 \end{proof}
\begin{remark}\label{rmk:bhat-john}
Let $B_1,B_2$ be bounded, invertible skew-symmetric operators
on $\mathcal H$, and let $G_1,G_2$ and $V_1,V_2$ be as in
Lemma~\ref{lem:bhat-john} for $B_1,B_2$, respectively.
Since each $V_i:\mathcal H\to G_i\oplus G_i$ is an orthogonal
isomorphism, the Hilbert space dimensions satisfy:
\begin{equation}\label{dimsum}
\quad\dim\mathcal H=\dim G_1+\dim G_1=\dim G_2+\dim G_2.
\end{equation}
Therefore, $\dim G_1=\dim G_2$, and when $\mathcal H$ is infinite dimensional, we also have \[\dim G_1=\dim G_2= \dim \mathcal H.\] 
\end{remark}
We are ready to prove Theorem \ref{lem:WNF}. The idea of the proof is to apply Lemma \ref{lem:bhat-john} to the operator $J$ to 
obtain the orthogonal symplectic coordinate map \(\Psi\) and then use the existing positive-invertible Williamson theorem to \(\Psi^TA\Psi\). 
\begin{proof}[Proof of Theorem \ref{lem:WNF}]
   By applying Lemma \ref{lem:bhat-john} to the skew-symmetric, invertible operator $J$; we get a closed subspace $G$
of $\mathcal H$, a positive, invertible operator $P$ on $G$, and an
orthogonal isomorphism $V:\mathcal H\rightarrow G\oplus G$, with $Vg=(g,0), \forall g\in G,$ and
\[
VJV^T=\begin{bmatrix}0&P\\-P&0\end{bmatrix}.
\]
By using the orthogonality of $V$, and the identity $J^2=-I$, we have
\begin{align*}
 -I_{G\oplus G}= (VJV^T)(VJV^T) =
\begin{bmatrix}0&P\\-P&0\end{bmatrix}
\begin{bmatrix}0&P\\-P&0\end{bmatrix} = -\begin{bmatrix}P^2&0\\0&P^2\end{bmatrix}
\end{align*}
Hence $P^2=I_G.$
Since $P$ is positive, this implies that $P = I_G$. That is, \begin{equation}
\label{eq:pf-bhat-john}
VJV^T=\begin{bmatrix}0&I_G\\-I_G&0\end{bmatrix}:=J_G
\Rightarrow VJ=J_GV.
\end{equation}
Now define $\Psi:=V^T:G\oplus G\rightarrow\mathcal H$. Then $\Psi$ is orthogonal and $\Psi^TJ\Psi=J_G$ proving (iii).

Next we show that $\mathcal{H} = G \oplus JG$ to prove (i). To this end, note first that \begin{align*}
  V(g - Jh) &= Vg - J_G Vh\\ &= (g,0) - J_G(h,0)\\& = (g,0) - (0,-h)\\& = (g,h), \text{ for } g,h\in G
\end{align*}
Therefore, \[\Psi(g,h)=V^T(g,h)=(g - Jh).\] Now, for any $x\in\mathcal H$, due to the orthogonality of $V$, $x=V^TVx$. Let $Vx=(g,h)\in G\oplus G.$ Then
\[
x= V^TVx = V^T(g,h)=g-Jh\in
G+J(G)
\]
So $H=G+J(G).$
Now we show that $G\perp J(G)$. For every $ g,h \in G,$ by \eqref{eq:pf-bhat-john}, we have
\begin{align*}
\langle Jg,h\rangle_{\mathcal H}
&=\langle V^TJ_GVg,V^TVh\rangle_{\mathcal H}\\
&=\langle V^TJ_G(g,0),V^T(h,0)\rangle_{\mathcal H}\\
&=\langle V^T(0,-g),V^T(h,0)\rangle_{\mathcal H}\\
&=\langle(0,-g),(h,0)\rangle_{G\oplus G}\\
&=0.
\end{align*}
 Hence, $\mathcal H = G \oplus J(G)$ proving (i). 

 To prove (ii), define
\[
  A_0:=\Psi^TA\Psi.
\]
Then $A_0$ is a bounded positive, invertible operator on
$G\oplus G$. By \cite[Corollary 4.4]{bv01}, there exist
a bounded positive invertible operator $D$ on $G$ and
a symplectic operator $L$ on $G\oplus G$
such that
\[
  A_0=L^T
  \begin{bmatrix}
    D & 0\\
    0 & D
  \end{bmatrix}L.
\]
Set $N:=L^{-1}$. Then
\[
  N^TJ_GN=J_G,
  \qquad
  N^TA_0N=
  \begin{bmatrix}
    D & 0\\
    0 & D
  \end{bmatrix}.
\]
Define the bounded invertible operator
\[
  M:=\Psi N\Psi^T:\mathcal H\to\mathcal H.
\]
Using (iii), we obtain
\[
\begin{aligned}
  M^TJM
  &=\Psi N^T(\Psi^TJ\Psi)N\Psi^T\\
  &=\Psi N^TJ_GN\Psi^T\\
  &=\Psi J_G\Psi^T
  =J.
\end{aligned}
\]
Thus $M$ is symplectic. Finally,
\[
\begin{aligned}
  \Psi^TM^TAM\Psi
  &=N^T(\Psi^TA\Psi)N\\
  &=N^TA_0N\\
  &=\begin{bmatrix}
    D & 0\\
    0 & D
  \end{bmatrix},
\end{aligned}
\]
proving (ii).
\end{proof}

\section{Proof of the Invariant Positive Inner Product Lemma}
\label{app:invariant-inner-product}

We include the averaging proof of the real Hilbert space formulation
of Sz.-Nagy's unitarisation theorem stated in
Lemma~\ref{lem:invariant-inner-product}.
This construction is similar to the invariant-inner-product
construction used in \cite[Theorem~10.5.4]{davies2007linear}.

\begin{proof}[Proof of Lemma~\ref{lem:invariant-inner-product}]
Since $T(-t)=T(t)^{-1}$, we have
\[
C^{-1}\|x\|\leq \|T(t)x\|\leq C\|x\|,
\]
for every $x\in\mathcal K$ and $t\in\mathbb R$.
Since the map $t\mapsto T(t)^TT(t)$ is norm-continuous on the compact
interval $[-r,r]$, its Riemann integral exists in the Banach space
$\mathcal B(\mathcal K)$ equipped with the operator norm. So for $r>0$, define
\[
G_r:=\frac1{2r}\int_{-r}^{r}T(t)^TT(t)\,dt.
\]
Then for every $x\in\mathcal K$,
\begin{equation}\label{eq:quadratic}
    \langle G_rx,x\rangle
=\frac1{2r}\int_{-r}^{r}\|T(t)x\|^2\,dt.
\end{equation}
Consequently,
\[
C^{-2}I\leq G_r\leq C^2I, \quad r>0
\]
Since $\mathcal K$ is separable, every norm-bounded sequence in
$\mathcal B(\mathcal K)$ has a weak operator convergent subsequence.
As $\|G_n\|\leq C^2$ for every $n\in\mathbb N$, there exist a
subsequence $\{G_{n_\ell}\}$ and an operator $G\in\mathcal B(\mathcal K)$
such that
\[
G_{n_\ell}\longrightarrow G
\quad\text{in the weak operator topology}.
\]
Since each $G_n$ is symmetric, $G$ is symmetric.
Passing to the limit in the quadratic form in \eqref{eq:quadratic} gives
\[
C^{-2}I\leq G\leq C^2I.
\]
Thus $G$ is positive and boundedly invertible. Fix $s\in\mathbb R$.
By the group property and a change of variables we have,
\[
\begin{aligned}
T(s)^TG_rT(s)
&=\frac1{2r}\int_{-r}^{r}
  T(s)^TT(t)^TT(t)T(s)\,dt\\
&=\frac1{2r}\int_{-r}^{r}
  T(t+s)^TT(t+s)\,dt\\
&=\frac1{2r}\int_{-r+s}^{r+s}
  T(t)^TT(t)\,dt.
\end{aligned}
\]
Put $I_r:=[-r,r]$, so that $I_r+s=[-r+s,r+s]$, and write
$H(t):=T(t)^TT(t)$. 
Subtracting $G_r$ and cancelling the integrals over
$I_r\cap(I_r+s)$, we obtain
\[
T(s)^TG_rT(s)-G_r
=\frac{1}{2r}\left(
  \int_{(I_r+s)\setminus I_r}H(t)\,dt
  -\int_{I_r\setminus(I_r+s)}H(t)\,dt
\right).
\]
If $|s|\leq 2r$, the intervals overlap in a set of length
$2r-|s|$, so each of the two set differences has length $|s|$.
If $|s|>2r$, the intervals are disjoint and each has length
$2r<|s|$. Thus each set difference has length at most $|s|$.
Since $\|H(t)\|=\|T(t)\|^2\leq C^2$, the triangle inequality gives
\[
\begin{aligned}
\bigl\|T(s)^TG_rT(s)-G_r\bigr\|
&\leq \frac{1}{2r}\left(
  \int_{(I_r+s)\setminus I_r}\|H(t)\|\,dt
  +\int_{I_r\setminus(I_r+s)}\|H(t)\|\,dt
\right)\\
&\leq \frac{C^2}{2r}\bigl(|s|+|s|\bigr)
 = \frac{C^2|s|}{r}.
\end{aligned}
\]

Taking $r=n_\ell$ and passing to the weak operator limit yields
\[
T(s)^TGT(s)=G.
\]
Since $s$ was arbitrary, the assertion follows.
\end{proof}
    
\bibliographystyle{amsplain}
\bibliography{reference}

@article {jw01,
    AUTHOR = {Williamson, John},
     TITLE = {On the {A}lgebraic {P}roblem {C}oncerning the {N}ormal {F}orms
              of {L}inear {D}ynamical {S}ystems},
   JOURNAL = {Amer. J. Math.},
  FJOURNAL = {American Journal of Mathematics},
    VOLUME = {58},
      YEAR = {1936},
    NUMBER = {1},
     PAGES = {141--163},
      ISSN = {0002-9327},
   MRCLASS = {DML},
  MRNUMBER = {1507138},
       DOI = {10.2307/2371062},
       URL = {https://doi.org/10.2307/2371062},
}

@article {rbt01,
    AUTHOR = {Bhatia, Rajendra and Jain, Tanvi},
     TITLE = {On symplectic eigenvalues of positive definite matrices},
   JOURNAL = {J. Math. Phys.},
  FJOURNAL = {Journal of Mathematical Physics},
    VOLUME = {56},
      YEAR = {2015},
    NUMBER = {11},
     PAGES = {112201, 16},
      ISSN = {0022-2488},
   MRCLASS = {15B48 (81R12)},
  MRNUMBER = {3425187},
MRREVIEWER = {Julio Ben\'{\i}tez},
       DOI = {10.1063/1.4935852},
       URL = {https://doi.org/10.1063/1.4935852},
}

@article {bv01,
    AUTHOR = {Bhat, B. V. Rajarama and John, Tiju Cherian},
     TITLE = {Real normal operators and {W}illiamson's normal form},
   JOURNAL = {Acta Sci. Math. (Szeged)},
  FJOURNAL = {Acta Universitatis Szegediensis. Acta Scientiarum
              Mathematicarum},
    VOLUME = {85},
      YEAR = {2019},
    NUMBER = {3-4},
     PAGES = {507--518},
      ISSN = {0001-6969},
   MRCLASS = {47B15 (47A05)},
  MRNUMBER = {4154702},
MRREVIEWER = {Tamara Bottazzi},
       DOI = {10.14232/actasm-018-570-5},
       URL = {https://doi.org/10.14232/actasm-018-570-5},
}

@article{bv02,
    AUTHOR = {Rajarama Bhat, B. V. and John, Tiju Cherian and Srinivasan,
              R.},
     TITLE = {Infinite mode quantum {G}aussian states},
   JOURNAL = {Rev. Math. Phys.},
  FJOURNAL = {Reviews in Mathematical Physics. A Journal for Both Review and
              Original Research Papers in the Field of Mathematical Physics},
    VOLUME = {31},
      YEAR = {2019},
    NUMBER = {9},
     PAGES = {1950030, 33},
      ISSN = {0129-055X},
   MRCLASS = {81S05 (46L60)},
  MRNUMBER = {4014466},
MRREVIEWER = {Pradip Kumar Das},
       DOI = {10.1142/S0129055X19500302},
       URL = {https://doi.org/10.1142/S0129055X19500302},
}

@phdthesis{john2018infinite,
  AUTHOR = {John, Tiju Cherian},
     TITLE = {Infinite {M}ode {Q}uantum {G}aussian {S}tates},
      NOTE = {Thesis (Ph.D.)--Indian Statistical Institute - Kolkata},
 PUBLISHER = {ProQuest LLC, Ann Arbor, MI},
      YEAR = {2018},
     PAGES = {99},
      ISBN = {979-8460-46550-7},
   MRCLASS = {Thesis},
  MRNUMBER = {4327086},
       URL = {http://gateway.proquest.com/openurl?url_ver=Z39.88-2004&rft_val_fmt=info:ofi/fmt:kev:mtx:dissertation&res_dat=xri:pqm&rft_dat=xri:pqdiss:28842688},
}

@phdthesis{atthesis,
  AUTHOR = {Tonny, Anmary},
     TITLE = {Symplectic Spectral Theory},
      NOTE = {Thesis (Ph.D.)--Cochin University of Science and Technology},
 PUBLISHER = {},
      YEAR = {2025},
     PAGES = {},
      ISBN = {},
   MRCLASS = {Thesis},
  MRNUMBER = {},
       URL = {},
}

@article{kamattonny2026simultaneous,
  title={Simultaneous Williamson's normal form for positive operators},
  author={Kamat, Rudra and Tonny, Anmary},
  journal={arXiv preprint arXiv:2610.04583},
  year={2026}
}

@book {mag01,
    AUTHOR = {de Gosson, Maurice A.},
     TITLE = {Symplectic methods in harmonic analysis and in mathematical
              physics},
    SERIES = {Pseudo-Differential Operators. Theory and Applications},
    VOLUME = {7},
 PUBLISHER = {Birkh\"{a}user/Springer Basel AG, Basel},
      YEAR = {2011},
     PAGES = {xxiv+337},
      ISBN = {978-3-7643-9991-7},
   MRCLASS = {53Dxx (35Sxx 37J05 42B37 47G30 81S30)},
  MRNUMBER = {2827662},
MRREVIEWER = {Miroslav Engli\v{s}},
       DOI = {10.1007/978-3-7643-9992-4},
       URL = {https://doi.org/10.1007/978-3-7643-9992-4},
}

@book {mag02,
    AUTHOR = {de Gosson, Maurice},
     TITLE = {Symplectic geometry and quantum mechanics},
    SERIES = {Operator Theory: Advances and Applications},
    VOLUME = {166},
      NOTE = {Advances in Partial Differential Equations (Basel)},
 PUBLISHER = {Birkh\"{a}user Verlag, Basel},
      YEAR = {2006},
     PAGES = {xx+367},
      ISBN = {978-3-7643-7574-4; 3-7643-7574-4},
   MRCLASS = {81S10 (53D05 53D12 81Q20)},
  MRNUMBER = {2241188},
MRREVIEWER = {Brian C. Hall},
       DOI = {10.1007/3-7643-7575-2},
       URL = {https://doi.org/10.1007/3-7643-7575-2},
}

@article {tyt01,
    AUTHOR = {Tam, Tin-Yau},
     TITLE = {Computing the {I}wasawa decomposition of a symplectic matrix
              by {C}holesky factorization},
   JOURNAL = {Appl. Math. Lett.},
  FJOURNAL = {Applied Mathematics Letters. An International Journal of Rapid
              Publication},
    VOLUME = {19},
      YEAR = {2006},
    NUMBER = {12},
     PAGES = {1421--1424},
      ISSN = {0893-9659},
   MRCLASS = {15A23},
  MRNUMBER = {2264201},
MRREVIEWER = {Jan H. Brandts},
       DOI = {10.1016/j.aml.2006.03.001},
       URL = {https://doi.org/10.1016/j.aml.2006.03.001},
}

@book {bchall,
    AUTHOR = {Hall, Brian C.},
     TITLE = {Quantum theory for mathematicians},
    SERIES = {Graduate Texts in Mathematics},
    VOLUME = {267},
 PUBLISHER = {Springer, New York},
      YEAR = {2013},
     PAGES = {xvi+554},
      ISBN = {978-1-4614-7115-8; 978-1-4614-7116-5},
   MRCLASS = {81-02 (46N50)},
  MRNUMBER = {3112817},
       DOI = {10.1007/978-1-4614-7116-5},
       URL = {https://doi.org/10.1007/978-1-4614-7116-5},
}

@article {AdRaSa14,
    AUTHOR = {Adesso, Gerardo and Ragy, Sammy and Lee, Antony R.},
     TITLE = {Continuous variable quantum information: {G}aussian states and
              beyond},
   JOURNAL = {Open Syst. Inf. Dyn.},
  FJOURNAL = {Open Systems \& Information Dynamics},
    VOLUME = {21},
      YEAR = {2014},
    NUMBER = {1-2},
     PAGES = {1440001, 47},
      ISSN = {1230-1612},
   MRCLASS = {81P45},
  MRNUMBER = {3190189},
       DOI = {10.1142/S1230161214400010},
       URL = {https://doi.org/10.1142/S1230161214400010},
}

@article {bhatia_jain_2021,
    AUTHOR = {Bhatia, Rajendra and Jain, Tanvi},
     TITLE = {Variational principles for symplectic eigenvalues},
   JOURNAL = {Canad. Math. Bull.},
  FJOURNAL = {Canadian Mathematical Bulletin. Bulletin Canadien de
              Math\'{e}matiques},
    VOLUME = {64},
      YEAR = {2021},
    NUMBER = {3},
     PAGES = {553--559},
      ISSN = {0008-4395},
   MRCLASS = {15A45 (47A75 49R05)},
  MRNUMBER = {4313549},
       DOI = {10.4153/S0008439520000648},
       URL = {https://doi.org/10.4153/S0008439520000648},
}

@article {logmaj,
    AUTHOR = {Hiai, Fumio and Lim, Yongdo},
     TITLE = {Log-majorizations for the (symplectic) eigenvalues of the
              {C}artan barycenter},
   JOURNAL = {Linear Algebra Appl.},
  FJOURNAL = {Linear Algebra and its Applications},
    VOLUME = {553},
      YEAR = {2018},
     PAGES = {129--144},
      ISSN = {0024-3795},
   MRCLASS = {47A64 (15A42 47B65 47L07 60B99)},
  MRNUMBER = {3809372},
       DOI = {10.1016/j.laa.2018.04.029},
       URL = {https://doi.org/10.1016/j.laa.2018.04.029},
}

@article {wolf,
    AUTHOR = {Idel, Martin and Soto Gaona, Sebasti\'{a}n and Wolf, Michael M.},
     TITLE = {Perturbation bounds for {W}illiamson's symplectic normal form},
   JOURNAL = {Linear Algebra Appl.},
  FJOURNAL = {Linear Algebra and its Applications},
    VOLUME = {525},
      YEAR = {2017},
     PAGES = {45--58},
      ISSN = {0024-3795},
   MRCLASS = {15A42 (15A18 15B48)},
  MRNUMBER = {3632235},
MRREVIEWER = {Pingping Zhang},
       DOI = {10.1016/j.laa.2017.03.013},
       URL = {https://doi.org/10.1016/j.laa.2017.03.013},
}

@article {jain2022derivatives,
    AUTHOR = {Jain, Tanvi and Mishra, H. K.},
     TITLE = {Derivatives of symplectic eigenvalues and a {L}idskii type
              theorem},
   JOURNAL = {Canad. J. Math.},
  FJOURNAL = {Canadian Journal of Mathematics. Journal Canadien de
              Math\'{e}matiques},
    VOLUME = {74},
      YEAR = {2022},
    NUMBER = {2},
     PAGES = {457--485},
      ISSN = {0008-414X},
   MRCLASS = {15B48 (15A18 15A42 15A54 81P45)},
  MRNUMBER = {4410998},
MRREVIEWER = {Oleg N. Kirillov},
       DOI = {10.4153/S0008414X2000084X},
       URL = {https://doi.org/10.4153/S0008414X2000084X},
}

@incollection {Par13,
    AUTHOR = {Parthasarathy, K. R.},
     TITLE = {The symmetry group of {G}aussian states in {$L^2(\Bbb R^n)$}},
 BOOKTITLE = {Prokhorov and contemporary probability theory},
    SERIES = {Springer Proc. Math. Stat.},
    VOLUME = {33},
     PAGES = {349--369},
 PUBLISHER = {Springer, Heidelberg},
      YEAR = {2013},
   MRCLASS = {81S25 (42B10 60B15 81R30)},
  MRNUMBER = {3070484},
MRREVIEWER = {Olga Bershtein},
       DOI = {10.1007/978-3-642-33549-5\_21},
       URL = {https://doi.org/10.1007/978-3-642-33549-5_21},
}

@article {tracemin,
    AUTHOR = {Son, Nguyen Thanh and Stykel, Tatjana},
     TITLE = {Symplectic eigenvalues of positive-semidefinite matrices and
              the trace minimization theorem},
   JOURNAL = {Electron. J. Linear Algebra},
  FJOURNAL = {Electronic Journal of Linear Algebra},
    VOLUME = {38},
      YEAR = {2022},
     PAGES = {607--616},
   MRCLASS = {15A18 (15B48 70G45)},
  MRNUMBER = {4494148},
MRREVIEWER = {Xin Liang},
       DOI = {10.13001/ela.2022.7351},
       URL = {https://doi.org/10.13001/ela.2022.7351},
}

@article{weedbrooketal2012,
  title={Gaussian quantum information},
  author={Weedbrook, Christian and Pirandola, Stefano and Garc{\'\i}a-Patr{\'o}n, Ra{\'u}l and Cerf, Nicolas J and Ralph, Timothy C and Shapiro, Jeffrey H and Lloyd, Seth},
  journal={Reviews of Modern Physics},
  volume={84},
  number={2},
  pages={621--669},
  year={2012},
  publisher={APS}
}

@article {vbkatp,
    AUTHOR = {Kiran Kumar, V. B. and Tonny, Anmary},
     TITLE = {On approximating the symplectic spectrum of
              infinite-dimensional operators},
   JOURNAL = {J. Math. Phys.},
  FJOURNAL = {Journal of Mathematical Physics},
    VOLUME = {65},
      YEAR = {2024},
    NUMBER = {4},
     PAGES = {Paper No. 042201, 19},
      ISSN = {0022-2488},
   MRCLASS = {47A10 (81P45)},
  MRNUMBER = {4726954},
MRREVIEWER = {Madjid Khakshour},
       DOI = {10.1063/5.0169600},
       URL = {https://doi.org/10.1063/5.0169600},
}

@article {tcjvbkatp,
    AUTHOR = {John, Tiju Cherian and Kiran Kumar, V. B. and Tonny, Anmary},
     TITLE = {An order relation between eigenvalues and symplectic
              eigenvalues of a class of infinite-dimensional operators},
   JOURNAL = {Quantum Stud. Math. Found.},
  FJOURNAL = {Quantum Studies. Mathematics and Foundations},
    VOLUME = {11},
      YEAR = {2024},
    NUMBER = {3},
     PAGES = {549--565},
      ISSN = {2196-5609},
   MRCLASS = {47A10 (46L60 47B07 47B15 81S10)},
  MRNUMBER = {4793851},
       DOI = {10.1007/s40509-024-00336-5},
       URL = {https://doi.org/10.1007/s40509-024-00336-5},
}

@article {hkm01,
    AUTHOR = {Mishra, H. K.},
     TITLE = {On generalization of Williamson’s theorem
to real symmetric matrices
},
   JOURNAL = {Accepted in Journal of Symplectic Geometry},
YEAR = {2026},
DOI = {},
}

@article {repsumtiju,
    AUTHOR = {Devendra, Repana and John, Tiju Cherian and Kappil, Sumesh},
     TITLE = {What is a {G}aussian channel, and when is it physically
              implementable using a multiport interferometer?},
   JOURNAL = {Philos. Trans. Roy. Soc. A},
  FJOURNAL = {Philosophical Transactions of the Royal Society A.
              Mathematical, Physical and Engineering Sciences},
    VOLUME = {383},
      YEAR = {2025},
    NUMBER = {2306},
     PAGES = {Paper No. 20240422, 18},
      ISSN = {1364-503X,1471-2962},
   MRCLASS = {81P47 (68Q12)},
  MRNUMBER = {4991683},
}

@article{arvindpramana,
  title={The real symplectic groups in quantum mechanics and optics},
  author={Arvind and Dutta, Biswadeb and Mukunda, N and Simon, R},
  journal={Pramana},
  volume={45},
  number={6},
  pages={471--497},
  year={1995},
  publisher={Springer}
}

@book {Parbook,
    AUTHOR = {Parthasarathy, K. R.},
     TITLE = {An introduction to quantum stochastic calculus},
    SERIES = {Modern Birkh\"{a}user Classics},
      NOTE = {[2012 reprint of the 1992 original] [MR1164866]},
 PUBLISHER = {Birkh\"{a}user/Springer Basel AG, Basel},
      YEAR = {1992},
     PAGES = {xii+290},
      ISBN = {978-3-0348-0565-0; 978-3-0348-0566-7},
   MRCLASS = {01A75},
  MRNUMBER = {3012668},
}

@article {Par10,
    AUTHOR = {Parthasarathy, K. R.},
     TITLE = {What is a {G}aussian state?},
   JOURNAL = {Commun. Stoch. Anal.},
  FJOURNAL = {Communications on Stochastic Analysis},
    VOLUME = {4},
      YEAR = {2010},
    NUMBER = {2},
     PAGES = {143--160},
      ISSN = {2688-6669},
   MRCLASS = {81S25 (46L53 47N50 60B15 81S05)},
  MRNUMBER = {2662722},
MRREVIEWER = {Adam\ G.\ Skalski},
       DOI = {10.31390/cosa.4.2.02},
       URL = {https://doi.org/10.31390/cosa.4.2.02},
}

@article {Par15,
    AUTHOR = {Parthasarathy, K. R.},
     TITLE = {Symplectic dilations, {G}aussian states and {G}aussian
              channels},
   JOURNAL = {Indian J. Pure Appl. Math.},
  FJOURNAL = {Indian Journal of Pure and Applied Mathematics},
    VOLUME = {46},
      YEAR = {2015},
    NUMBER = {4},
     PAGES = {419--439},
      ISSN = {0019-5588,0975-7465},
   MRCLASS = {60K40 (15A60)},
  MRNUMBER = {3383402},
       DOI = {10.1007/s13226-015-0144-5},
       URL = {https://doi.org/10.1007/s13226-015-0144-5},
}

@INPROCEEDINGS{Yeh1992-tp,
   title       = "{Infinite-Mode Squeezed Coherent States and Non-Equilibrium
                  Statistical Mechanics (Phase-Space-Picture Approach)}",
   author      = "Yeh, L",
   booktitle   = "{2nd international workshop on squeezed states and uncertainty
                  relations}",
   institution = "Lawrence Berkeley Lab., CA (United States). Funding
                  organisation: USDOE, Washington, DC (United States); National
                  Science Foundation, Washington, DC (United States)",
   month       =  aug,
   year        =  1992,
   url         = "https://escholarship.org/content/qt0vk446nc/qt0vk446nc.pdf?t=p0t1kw"
 }

@book{hofer,
    AUTHOR = {Hofer, Helmut and Zehnder, Eduard},
     TITLE = {Symplectic invariants and {H}amiltonian dynamics},
    SERIES = {Modern Birkh\"{a}user Classics},
   EDITION = {1994},
 PUBLISHER = {Birkh\"{a}user Verlag, Basel},
      YEAR = {2011},
     PAGES = {xiv+341},
      ISBN = {978-3-0348-0103-4},
   MRCLASS = {53D35 (37J05 53D40 70G45 70H05)},
  MRNUMBER = {2797558},
       DOI = {10.1007/978-3-0348-0104-1},
       URL = {https://doi.org/10.1007/978-3-0348-0104-1},
}

@book {arnold,
    AUTHOR = {Arnold, V. I.},
     TITLE = {Mathematical methods of classical mechanics},
    SERIES = {Graduate Texts in Mathematics},
    VOLUME = {60},
      NOTE = {Translated from the 1974 Russian original by K. Vogtmann and
              A. Weinstein,
              Corrected reprint of the second (1989) edition},
 PUBLISHER = {Springer-Verlag, New York},
      YEAR = {[1989?]},
     PAGES = {xvi+516},
      ISBN = {0-387-96890-3},
   MRCLASS = {70-02 (58F05 58Fxx 70Hxx)},
  MRNUMBER = {1345386},
}

@book{davies2007linear,
  author    = {Davies, E. Brian},
  title     = {Linear Operators and their Spectra},
  series    = {Cambridge Studies in Advanced Mathematics},
  volume    = {106},
  publisher = {Cambridge University Press},
  address   = {Cambridge},
  year      = {2007},
  doi       = {10.1017/CBO9780511618864},
  isbn      = {9780521866293}
}

@article{son_absil_gao_stykel2021,
  author  = {Son, Nguyen Thanh and Absil, P.-A. and Gao, Bin
             and Stykel, Tatjana},
  title   = {Computing Symplectic Eigenpairs of Symmetric
             Positive-Definite Matrices via Trace Minimization
             and Riemannian Optimization},
  journal = {SIAM Journal on Matrix Analysis and Applications},
  volume  = {42},
  number  = {4},
  pages   = {1732--1757},
  year    = {2021},
  doi     = {10.1137/21M1390621}
}

@inproceedings{john_mishra_guha2025pun,
  author        = {John, Tiju Cherian and Mishra, Hemant K.
                   and Guha, Saikat},
  title         = {A Complete Characterization of Passive Unitary
                   Normalizable ({PUN}) Gaussian States},
  booktitle     = {2025 IEEE International Symposium on Information
                   Theory (ISIT)},
  publisher     = {IEEE},
  year          = {2025},
  doi           = {10.1109/ISIT63088.2025.11195518},
  eprint        = {2504.20979},
  archivePrefix = {arXiv},
  primaryClass  = {quant-ph},
  note          = {Expanded version available as arXiv:2504.20979}
}

@book{arnold1989mechanics,
  author    = {Arnold, V. I.},
  title     = {Mathematical Methods of Classical Mechanics},
  edition   = {Second},
  series    = {Graduate Texts in Mathematics},
  volume    = {60},
  publisher = {Springer-Verlag},
  address   = {New York},
  year      = {1989},
  doi       = {10.1007/978-1-4757-2063-1}
}

@article{rossignoli_kowalski2009,
  author  = {Rossignoli, R. and Kowalski, A. M.},
  title   = {Stability, complex modes, and nonseparability in
             rotating quadratic potentials},
  journal = {Physical Review A},
  volume  = {79},
  number  = {6},
  pages   = {062103},
  year    = {2009},
  doi     = {10.1103/PhysRevA.79.062103}
}

@article{cook1966hilbertian,
  author  = {Cook, J. M.},
  title   = {Complex {Hilbertian} structures on stable linear
             dynamical systems},
  journal = {Journal of Mathematics and Mechanics},
  volume  = {16},
  number  = {4},
  pages   = {339--349},
  month   = oct,
  year    = {1966},
  doi     = {10.1512/iumj.1967.16.16024}
}

@techreport{segal1966conjugacy,
  author      = {Segal, Irving E.},
  title       = {Conjugacy to Unitary Groups Within the
                 Infinite-Dimensional Symplectic Group},
  institution = {Argonne National Laboratory},
  number      = {ANL-7216},
  address     = {Argonne, Illinois},
  month       = jun,
  year        = {1966}
}

@article{KadisonSinger1957,
  author  = {Kadison, Richard V. and Singer, I. M.},
  title   = {Three test problems in operator theory},
  journal = {Pacific Journal of Mathematics},
  year    = {1957},
  volume  = {7},
  number  = {2},
  pages   = {1101--1106},
  doi     = {10.2140/pjm.1957.7.1101}
}

@ARTICLE{Nam2016-ps,
  title     = "{Diagonalization of bosonic quadratic Hamiltonians by Bogoliubov
               transformations}",
  author    = "Nam, Phan Thành and Napiórkowski, Marcin and Solovej, Jan Philip",
  journal   = "Journal of Functional Analysis",
  publisher = "Elsevier BV",
  volume    =  270,
  number    =  11,
  pages     = "4340--4368",
  month     =  jun,
  year      =  2016,
  url       = "http://dx.doi.org/10.1016/j.jfa.2015.12.007",
  doi       = "10.1016/j.jfa.2015.12.007",
  issn      = "0022-1236,1096-0783",
  language  = "en"
}
				
 \end{document}